\documentclass[a4paper,12pt]{article}
\usepackage[T1]{fontenc}\usepackage{lmodern}
\usepackage[utf8]{inputenc}
\usepackage[english]{babel}
\usepackage{amsmath,amssymb,amsthm,mathtools}
\usepackage[margin=2.5cm]{geometry}

\usepackage{tikz}
\usetikzlibrary{decorations.pathreplacing}
\usepackage[hidelinks]{hyperref}
\numberwithin{equation}{section}
\newtheorem{theorem}{Theorem}[section]
\newtheorem{proposition}[theorem]{Proposition}
\newtheorem{lemma}[theorem]{Lemma}
\newtheorem{corollary}[theorem]{Corollary}
\theoremstyle{definition}
\newtheorem{definition}[theorem]{Definition}
\theoremstyle{remark}
\newtheorem{remark}[theorem]{Remark}

\newcommand{\R}{\mathbb R}
\newcommand{\dd}{\,\mathrm d}
\newcommand{\ga}{\gamma}
\newcommand{\ph}{\varphi}
\newcommand{\Pg}{P_\gamma}
\newcommand{\cH}{\mathcal H}

\newcommand{\cD}{\mathcal D}
\newcommand{\cG}{\mathcal G}
\newcommand{\dist}{\operatorname{dist}}
\newcommand{\barc}{\mathbf b}
\newcommand{\asym}{\mathfrak a}
\newcommand{\asymone}{\mathfrak a_1}
\newcommand{\Exc}{\operatorname{Exc}_1}
\newcommand{\capg}{\mathrm{cap}}
\newcommand{\gap}{\mathrm{gap}}
\newcommand{\cR}{\mathsf R}
\newcommand{\cN}{\mathcal N}
\newcommand{\dP}{\dd P_\ga}
\newcommand{\Ut}{\mathsf u}
\hypersetup{pdftitle={Reverse Faber-Krahn inequalities for the Hermite operator with negative Robin parameter},pdfauthor={Francesco Chiacchio, Nunzia Gavitone}}

\title{Reverse Faber--Krahn inequalities\\ for the Hermite operator\\ with negative Robin parameter}
\author{Francesco Chiacchio\thanks{Universit\`a degli Studi di Napoli Federico~II, Dipartimento di Matematica e Applicazioni ``R.~Caccioppoli'', Via Cintia, Complesso Universitario Monte S.~Angelo, 80126 Napoli, Italy. Email addresses: \texttt{francesco.chiacchio@unina.it}, \texttt{nunzia.gavitone@unina.it}} \and Nunzia Gavitone\footnotemark[1]}
\date{}

\begin{document}
\maketitle
\begin{abstract}
We prove reverse Faber--Krahn inequalities for the first eigenvalue
$\lambda_b(\Omega)$ of the Hermite operator with negative Robin parameter
$\beta=-b<0$, when $\Omega$ belongs to a class $\cG_n$ of Lipschitz domains of $\R^n$,
defined by compactness conditions on the weighted Sobolev space. At fixed Gaussian measure we
prove that half-spaces are the unique maximizers for all sufficiently small $b$, with a threshold
depending only on the measure, while the comparison fails for large $b$. It holds for every $b>0$
when the complement of $\Omega$ is convex and has Gaussian measure at least $1/2$, a value that
cannot be lowered uniformly in the dimension. At fixed Gaussian perimeter we prove that the
half-space of that perimeter and measure at most $1/2$ is the maximizer for small $b$ among
all domains in $\cG_n$ of measure at most $1/2$, and for every $b>0$ when the complement has
a convex component of measure at least $1/2$, or when the Gaussian mean curvature of the boundary
is suitably bounded from below. The threshold $1/2$ in the convex-component condition cannot be
lowered.
\end{abstract}

\noindent\textbf{2020 Mathematics Subject Classification.} 35P15, 49Q10, 49R05, 60E15, 28C20, 52A40.\\
\textbf{Key words and phrases.} Hermite operator, Robin eigenvalue, reverse Faber--Krahn inequality,
Gaussian isoperimetric inequality, parallel sets.

\section{Introduction}\label{sec:intro}

Let $\ga=\ga_n$ be the standard Gaussian measure on $\R^n$, with density
$\phi_n(x)=(2\pi)^{-n/2}e^{-|x|^2/2}$, and let $\Omega\subset\R^n$ be an open set with
locally Lipschitz boundary. For $\beta\in\R\setminus\{0\}$ we consider, as in~\cite{CG}, the eigenvalue
problem for the Hermite operator with Robin boundary condition
\begin{equation}\label{eq:problem}
\begin{cases}
-\operatorname{div}\big(\phi_n(x)\nabla u\big)=\lambda\,\phi_n(x)\,u&\text{in }\Omega,\\[4pt]
\dfrac{\partial u}{\partial\nu}+\beta\,u=0&\text{on }\partial\Omega ,
\end{cases}
\end{equation}
where $\nu$ is the unit outer normal to $\partial\Omega$. The aim of this paper is to study
the first eigenvalue of \eqref{eq:problem} when $\beta$ is negative, and to prove that, under
suitable assumptions, half-spaces maximize it among the sets of given Gaussian measure or of
given Gaussian perimeter. Throughout the paper we write $\beta=-b$ with $b>0$, so that the
boundary condition becomes $\frac{\partial u}{\partial\nu}=bu$, and we denote the first
eigenvalue by $\lambda_b(\Omega)$.

The motivation comes from the analogous problem for the Laplacian,
where the role of the half-spaces is played by the balls. For the first eigenvalue of the
Laplacian with negative Robin parameter, under a measure constraint, Bareket~\cite{B}
conjectured that the ball is the maximizer, and proved a local result for nearly circular planar
domains in a restricted parameter range. Freitas and Krej\v{c}i\v{r}\'ik~\cite{FK} disproved the
conjecture for large coupling in every dimension $n\ge2$, using spherical shells, and proved it
for sufficiently small coupling among bounded planar domains with sufficiently regular boundary.
More recently, Gavitone, Krej\v{c}i\v{r}\'ik and Paoli~\cite{GKP} established the small-coupling
comparison for bounded convex domains in every dimension, with a threshold depending on the
volume and the dimension. At fixed perimeter, the Euclidean ball is the maximizer for every
negative parameter among sufficiently regular bounded planar domains~\cite{AFK}, and among
bounded convex domains in every dimension~\cite{BFNT}. For exterior domains, Krej\v{c}i\v{r}\'ik
and Lotoreichik~\cite{KL1} proved the corresponding planar comparison for compact convex
obstacles, at fixed perimeter or area; in~\cite{KL2} convexity is removed for smooth simply
connected planar obstacles. Thus, in the Euclidean setting, the answer depends on the
constraint: at fixed volume the ball is the maximizer only for small coupling, while at fixed
perimeter it is the maximizer for every negative parameter, at least among convex sets.
In Gauss space the isoperimetric sets are the half-spaces, and
the natural question is whether they play, for problem \eqref{eq:problem} with $\beta<0$, the
role of the balls in the Euclidean results just described. When $\beta>0$, problem
\eqref{eq:problem} has been studied in~\cite{CG}, where it is proved that half-spaces minimize
the first eigenvalue under a Gaussian measure constraint, and that they are the only
minimizers. The same holds in the Dirichlet case, which formally corresponds to $\beta=+\infty$,
as proved in~\cite{E2,BCF} by Gaussian symmetrization. For $\beta<0$ the boundary term of
the Rayleigh quotient changes sign, the first eigenvalue is negative, and the question becomes
whether half-spaces \emph{maximize} $\lambda_b$ at fixed Gaussian measure $\ga(\Omega)$ or at fixed
Gaussian perimeter $\Pg(\Omega)=\int_{\partial\Omega}\phi_n\dd\cH^{n-1}$, that is, whether a
reverse Faber--Krahn inequality holds. Two features distinguish the Gaussian setting from the
Euclidean one. First, a perimeter constraint does not identify a single half-space: for
$0<p<(2\pi)^{-1/2}$ there are, up to rotations, two half-spaces of Gaussian perimeter $p$, one
of measure smaller than $\frac12$ and one of measure larger than $\frac12$, with different
eigenvalues. Second, the Steiner formula for the parallel sets of convex bodies, which is the
geometric input of the Euclidean proofs, is replaced by Ehrhard's inequality, which gives
the required bound on the parallel sets of a convex set only when its Gaussian measure is at
least $\frac12$. As we shall see, at fixed measure the answer depends on the Robin parameter,
as in the Euclidean case, while at fixed perimeter we obtain the comparison for every $b>0$
only under additional geometric assumptions.

Throughout the paper, $\Omega$ belongs to the class $\cG_n$ of~\cite[Definition~2.1]{CG}: the
domains $\Omega\subsetneq\R^n$ with locally Lipschitz boundary such that the weighted Sobolev space
$H^1(\Omega,\phi_n)$ is compactly embedded in $L^2(\Omega,\phi_n)$ and the trace operator from
$H^1(\Omega,\phi_n)$ into $L^2(\partial\Omega,\phi_n)$ is well defined and compact (see
Definition~\ref{def:adm}). In this class problem \eqref{eq:problem} has a first eigenvalue, which
is the minimum of the associated Rayleigh quotient, and $\lambda_b(\Omega)<0$ for every
$b>0$.

Our first main result states that, at fixed Gaussian measure, half-spaces
maximize $\lambda_b$ in the whole class $\cG_n$ when $b$ is small, with a threshold independent
of the dimension. More precisely, denoting by $\Omega^\sharp$ a
half-space with the same Gaussian measure as $\Omega$, we have the following result.

\begin{theorem}\label{thm:F}
Let $n\ge1$, let $\Omega\in\cG_n$ and let
$m=\ga(\Omega)$. Then there exists $b_*(m)>0$, depending only on $m$, such that for every
$0<b\le b_*(m)$,
\begin{equation}\label{comp}
\lambda_b(\Omega)\le\lambda_b(\Omega^\sharp).
\end{equation}
Moreover, equality holds in \eqref{comp} if and only if $\Omega=\Omega^\sharp$, modulo a rotation
about the origin.
\end{theorem}

Theorem~\ref{thm:F} is the Gaussian counterpart of the small-coupling results
of~\cite{FK,GKP}; here neither convexity nor boundedness is required.
As in the Euclidean case~\cite{FK}, the restriction to small $b$ cannot be removed: for every
fixed measure, the slabs of Proposition~\ref{prop:far} are counterexamples whenever
$\lambda_b(\Omega^\sharp)<-1/2$, hence for all sufficiently large $b$.

The comparison \eqref{comp} holds for every $b>0$ when the complement of $\Omega$ is convex and has
Gaussian measure at least $1/2$, as stated in the following result.

\begin{theorem}\label{thm:A}
Let $n\ge1$ and let $\Omega\in\cG_n$ be such that $F=\R^n\setminus\Omega$ is convex and
$\ga(F)\ge\frac12$. Then, for every $b>0$,
\[
\lambda_b(\Omega)\le\lambda_b(\Omega^\sharp).
\]
If equality holds for one $b>0$, then $\Omega=\Omega^\sharp$, modulo a rotation about the origin.
\end{theorem}

Theorem~\ref{thm:A} is the Gaussian counterpart of the planar exterior-domain
comparisons in~\cite{KL1,KL2}. The assumption $\Omega\in\cG_n$ is satisfied, for instance,
whenever $F$ is bounded and $n\ge2$ (see Remark~\ref{rem:class}).

Both geometric assumptions matter for large $b$. The slabs in
Proposition~\ref{prop:far} show that a large convex component of the complement
does not suffice. Exteriors of small balls give counterexamples with convex
complement in dimensions $n\ge2$ (Proposition~\ref{prop:smallball}). Moreover, the threshold $1/2$ on the
measure of the complement cannot be lowered uniformly in the dimension
(Theorem~\ref{thm:uniform-threshold}).

\begin{figure}[ht]
\centering
\begin{tikzpicture}[>=stealth]
\begin{scope}
\draw[->] (-3.1,0)--(3.3,0) node[below]{$t$};
\draw[->] (0,0)--(0,2.75);
\draw[thick,domain=-3:3,samples=90] plot (\x,{2.194*exp(-\x*\x/2)});
\draw[dashed] (-3,1.331)--(3,1.331);
\draw[dashed] (-1,0)--(-1,1.331) (1,0)--(1,1.331);
\node[below] at (-1,0) {$-\sigma_p$};
\node[below] at (1,0) {$\sigma_p$};
\node[left] at (-3,1.331) {$p$};
\node[above right] at (0,2.15) {\small$(2\pi)^{-1/2}$};
\node[right] at (1.55,0.95) {\small$(2\pi)^{-1/2}e^{-t^2/2}$};
\end{scope}
\begin{scope}[xshift=8.2cm]
\fill[black!12] (-3,0.25) rectangle (1,2.65);
\fill[black!35] (-3,0.25) rectangle (-1,2.65);
\draw[thick] (-1,0.25)--(-1,2.65);
\draw[thick] (1,0.25)--(1,2.65);
\draw[->] (-3.1,1.45)--(3.3,1.45) node[below]{$x_1$};
\fill (0,1.45) circle (1.2pt) node[below]{\small$0$};
\node[above] at (-1,2.65) {\small$x_1=-\sigma_p$};
\node[above] at (1,2.65) {\small$x_1=\sigma_p$};
\draw[decorate,decoration={brace,mirror,amplitude=4pt}] (-3,0.15)--(-1,0.15) node[midway,below=4pt]{$S^-_p$};
\draw[decorate,decoration={brace,mirror,amplitude=4pt}] (-3,-0.55)--(1,-0.55) node[midway,below=4pt]{$S^+_p$};
\end{scope}
\end{tikzpicture}
\caption{\small Left: the number $\sigma_p\ge0$. Right: the two half-spaces of Gaussian perimeter
$p<(2\pi)^{-1/2}$; the Gaussian measure of $S^-_p$ is smaller than $\frac12$, and that of $S^+_p$ is
larger than $\frac12$.}\label{fig:halfspaces}
\end{figure}
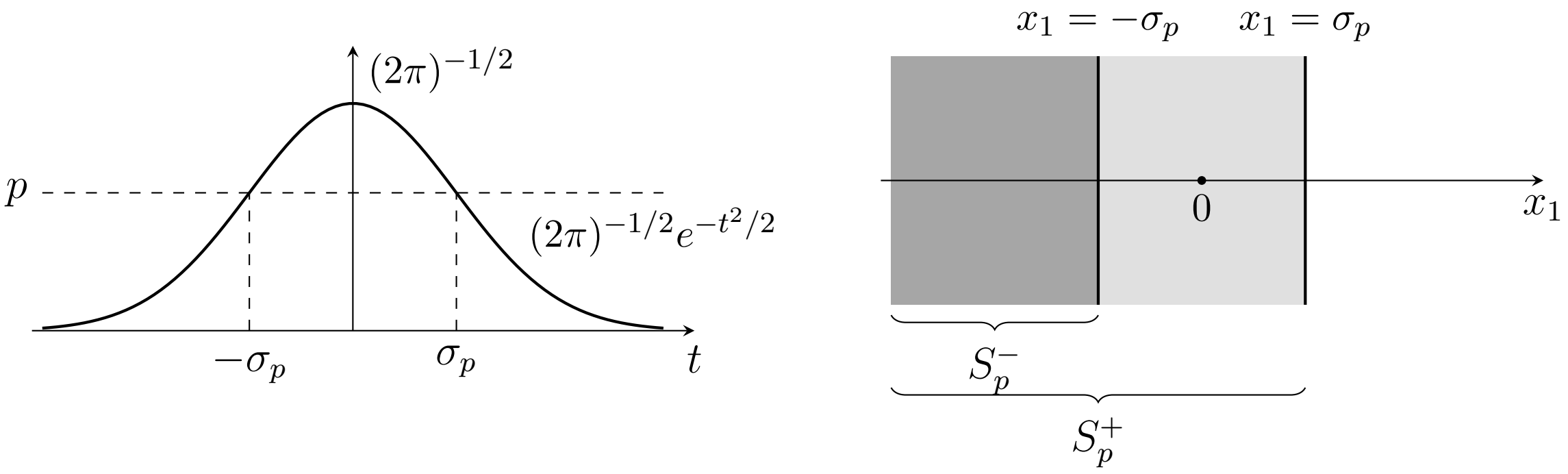

We turn to the perimeter constraint. For $0<p\le(2\pi)^{-1/2}$ let $\sigma_p\ge0$ be defined by $(2\pi)^{-1/2}e^{-\sigma_p^2/2}=p$. Then, up to orthogonal transformations, the half-spaces of Gaussian
perimeter $p$ are the following two (see Figure~\ref{fig:halfspaces}), which coincide when
$p=(2\pi)^{-1/2}$:
\[
S^-_p=\{x\in\R^n:\ x_1<-\sigma_p\},\qquad S^+_p=\{x\in\R^n:\ x_1<\sigma_p\}.
\]

Our first result at fixed perimeter is the following.

\begin{theorem}\label{thm:G}
Let $n\ge1$ and $0<p\le(2\pi)^{-1/2}$, and let $\Omega\in\cG_n$ with $\Pg(\Omega)=p$ and
$\ga(\Omega)\le\frac12$. Then there exists $b_0(p)>0$, depending only on $p$, such that for every
$0<b\le b_0(p)$,
\begin{equation}\label{comp_p}
\lambda_b(\Omega)\le\lambda_b(S^-_p).
\end{equation}
Moreover, equality holds in \eqref{comp_p} if and only if $\Omega=S^-_p$, modulo a rotation
about the origin.
\end{theorem}

Theorem~\ref{thm:G} follows from the fixed-measure comparison in
Theorem~\ref{thm:F}. The comparison set is $S^-_p$, since
the competitor is assumed to have measure at most $1/2$; note that, for $p<(2\pi)^{-1/2}$, the
other half-space $S^+_p$ has a strictly larger
first eigenvalue (Proposition~\ref{prop:halfmono}).
Whether \eqref{comp_p} holds for every $b>0$ in the class of Theorem~\ref{thm:G}, as in the Euclidean results
of~\cite{AFK,BFNT}, remains open.

The comparison \eqref{comp_p} holds for every $b>0$ when the complement of $\Omega$ has a convex component
with Gaussian measure at least $1/2$, as stated in the following result.

\begin{theorem}\label{thm:C}
Let $n\ge1$ and $0<p\le(2\pi)^{-1/2}$, and let $\Omega\in\cG_n$ with $\Pg(\Omega)=p$ be such that
$\R^n\setminus\Omega$ has a convex connected component $F_0$ with $\ga(F_0)\ge\frac12$. Then,
for every $b>0$,
\[
\lambda_b(\Omega)\le\lambda_b(S^-_p).
\]
If equality holds for one $b>0$, then $\Omega=S^-_p$, modulo a rotation about the origin.
The same conclusions hold if $\Pg(\Omega)\le p$.
\end{theorem}

The threshold $1/2$ in Theorem~\ref{thm:C} cannot be lowered: in every dimension $n\ge2$ there are
complements of balls of measure arbitrarily close to $1/2$ whose first eigenvalue, for small $b$,
is larger than those of both half-spaces of the same perimeter (Corollary~\ref{cor:optimal}).
A lower bound on the Gaussian mean curvature of the boundary gives another comparison
for all $b>0$, without convexity assumptions (Theorem~\ref{thm:curv}).

Let us finally comment on the methods. In the Euclidean setting, the comparison results
of~\cite{FK,GKP,AFK,BFNT,KL2} are obtained by the method of parallel coordinates, that is, by
means of test functions which depend only on the distance from the boundary. In Gauss space
this method gives Theorems~\ref{thm:A} and~\ref{thm:C}, through a bound on the inner parallel sets
(Theorem~\ref{thm:layer}). Such a bound does not involve $b$ and yields the comparison for every
$b>0$; hence it cannot hold in the generality of Theorem~\ref{thm:F}, since at fixed measure the
comparison fails for large $b$. The proof of Theorem~\ref{thm:F} uses instead a test function
which depends only on the distance from a hyperplane, together with the quantitative
isoperimetric inequality of~\cite{BBJ}.

The structure of the paper is the following: Section~\ref{sec:setting} contains the Gaussian isoperimetric inequality, along with some
preliminary results on the eigenvalue problem \eqref{eq:problem} and on the inner parallel sets.
Section~\ref{sec:half} is devoted to the Robin problem in a half-space and to the comparison
criterion based on the inner parallel sets (Theorem~\ref{thm:layer}). The proofs at fixed measure and fixed perimeter are
in Sections~\ref{sec:measure} and~\ref{sec:perimeter}, respectively.

\section{Preliminary results}\label{sec:setting}

\subsection{The Gaussian isoperimetric inequality}\label{sec:isop}

Let $\phi_n$ denote the density of the normalized Gaussian measure in $\R^n$, that is,
\[
\phi_n(x)=\frac1{(2\pi)^{n/2}}\exp\Big(-\frac{|x|^2}2\Big).
\]
The Gaussian perimeter of a Lebesgue measurable set $A\subset\R^n$ is defined as
\[
\Pg(A)=
\begin{cases}
\displaystyle\int_{\partial^* A}\phi_n\dd\cH^{n-1}&\text{if $A$ has locally finite perimeter,}\\[2mm]
+\infty&\text{otherwise,}
\end{cases}
\]
where $\partial^* A$ is the reduced boundary and $\cH^{n-1}$ denotes the $(n-1)$-dimensional
Hausdorff measure; for open sets with locally Lipschitz boundary, the same integral can be taken
over the topological boundary. The Gaussian measure of $A$ is given by
\[
\ga(A)=\int_A\phi_n(x)\dd x\in[0,1].
\]
For a set $E$ of locally finite perimeter, write $\nu_E$ for its measure-theoretic outer normal.
Its relative Gaussian perimeter in a Borel set $A$ is
\begin{equation}\label{G:eq:relativeperimeter}
P_\ga(E;A)=\int_{\partial^*E\cap A}\phi_n\dd\cH^{n-1},
\end{equation}
and in surface integrals we write $\dP$ for $\phi_n\dd\cH^{n-1}$, the underlying set being specified
by the domain of integration. Sets of finite perimeter are understood up to null sets.

Let $t\in\R$; we use the notation
\begin{equation}\label{eq:St}
S_t=\{x=(x_1,\dots,x_n)\in\R^n:\ x_1<t\}.
\end{equation}
Every half-space is the image of some $S_t$ under a rotation (that is, an orthogonal transformation, which for $n=1$ may be the reflection $x\mapsto-x$). We call \emph{slab} any set of
the form $\{x\in\R^n:\ a<x_1<c\}$, with $-\infty<a<c<+\infty$, its closure, and their images under
a rotation. Denoting by $\ph=\phi_1$ and by
$\Phi(t)=\int_{-\infty}^t\ph(s)\dd s$ the density and the distribution function of the
one-dimensional Gaussian measure, we have
\[
\ga(S_t)=\Phi(t),\qquad\Pg(S_t)=\ph(t).
\]
If $\Omega\subset\R^n$ is a Lebesgue measurable set with $0<\ga(\Omega)<1$, its Gaussian symmetrization, $\Omega^\sharp$, is
\begin{equation}\label{eq:sharp}
\Omega^\sharp=S_{\sigma^\sharp},
\end{equation}
where $\sigma^\sharp$ is such that
\[
\ga(\Omega)=\ga(\Omega^\sharp)=\Phi(\sigma^\sharp),\qquad\text{that is,}\qquad\sigma^\sharp=\Phi^{-1}(\ga(\Omega)).
\]
The isoperimetric function in Gauss space, $g(s)$, is given by
\[
g:\ s\in(0,1)\ \longmapsto\ g(s)=\ph\big(\Phi^{-1}(s)\big)=\frac1{\sqrt{2\pi}}\exp\Big(-\frac{\big(\Phi^{-1}(s)\big)^2}{2}\Big).
\]
Note, indeed, that the Gaussian perimeter of any half-space of Gaussian measure $s\in(0,1)$ is
equal to $g(s)$. In what follows we recall the celebrated Gaussian isoperimetric inequality (see~\cite{ST,Bor,E}, and~\cite{CK,CFMP} for the equality case).

\begin{theorem}\label{thm:isop}
If $\Omega\subset\R^n$ is a Lebesgue measurable set with $0<\ga(\Omega)<1$, it holds that
\begin{equation}\label{eq:isop}
\Pg(\Omega)\ \ge\ \Pg(\Omega^\sharp)=g(\ga(\Omega)),
\end{equation}
where equality holds if and only if $\Omega$ is equivalent to a half-space, that is,
$\ga(\Omega\mathbin{\triangle} S)=0$ for some half-space $S$.
\end{theorem}

An open set with locally Lipschitz boundary which is equivalent to a half-space coincides with
it, being the interior of its closure; hence, for such sets, equality holds in \eqref{eq:isop} if
and only if $\Omega$ is a half-space.

The function $g$ satisfies $g(s)=g(1-s)$, it is increasing on $(0,\frac12]$
and $g(\frac12)=\ph(0)=(2\pi)^{-1/2}$. Hence, for $0<p\le\ph(0)$, the number $\sigma_p\ge0$ of the
Introduction is the unique solution of $\ph(\sigma_p)=p$, and the half-spaces defined there are
\[
S^-_p=S_{-\sigma_p},\qquad S^+_p=S_{\sigma_p} ,
\]
with $\ga(S^-_p)=\Phi(-\sigma_p)\le\frac12$. Since $g$ is increasing on $(0,\frac12]$, \eqref{eq:isop} can be read
as an upper bound for the measure:
\begin{equation}\label{eq:revisop}
\ga(\Omega)\le\tfrac12,\quad\Pg(\Omega)=p\le\ph(0)\qquad\Longrightarrow\qquad\ga(\Omega)\le\Phi(-\sigma_p)=\ga(S^-_p),
\end{equation}
with equality only for half-spaces. For sets of measure larger than $\frac12$ the same inequality
gives $\ga(\Omega)\ge\Phi(\sigma_p)$: at a given perimeter $p<\ph(0)$ the measures in
$(\Phi(-\sigma_p),\Phi(\sigma_p))$ do not occur.

For a closed
set $A\subset\R^n$ and $s\ge0$ let
\[
d_A(x)=\dist(x,A),\qquad A^s=\{x\in\R^n:\ d_A(x)\le s\}.
\]
Then, for every closed set $A$ with $0<\ga(A)<1$ and every $s>0$ (see~\cite{Bor,ST}),
\begin{equation}\label{eq:isopnbhd}
\ga(A^s)\ \ge\ \Phi\big(\Phi^{-1}(\ga(A))+s\big).
\end{equation}
Moreover, the Brunn--Minkowski-type inequality in Gauss space, due to Ehrhard~\cite{E}, states that, for closed convex
sets $A,B\subset\R^n$ with positive measure and $\theta\in(0,1)$,
\begin{equation}\label{eq:ehrhard}
\Phi^{-1}\big(\ga(\theta A+(1-\theta)B)\big)\ \ge\ \theta\,\Phi^{-1}(\ga(A))+(1-\theta)\,\Phi^{-1}(\ga(B)),
\end{equation}
with the convention $\Phi^{-1}(1)=+\infty$.

Finally, we recall the quantitative version of the Gaussian isoperimetric inequality. For $0<\ga(E)<1$ define
\begin{equation}\label{G:eq:deficits}
\begin{gathered}
D(E)=P_\ga(E)-g(\ga(E)),\qquad
\barc(E)=\int_E x\dd\ga,\\
\asym(E)=g(\ga(E))-|\barc(E)|.
\end{gathered}
\end{equation}
The norm of the barycentre is at most $g(\ga(E))$, by rearranging in its direction. Thus $\asym\ge0$, and it equals the minimum distance from $\barc(E)$ to the barycentre of a half-space with the same measure.

The quantitative Gaussian isoperimetric inequality in \cite{BBJ} states, in our normalization, that there is an absolute constant $c_B\ge1$ such that, for every set $E$ of finite Gaussian perimeter with $0<\ga(E)<1$,
\begin{equation}\label{G:eq:BBJ}
\asym(E)\le c_B(1+\sigma^2)D(E),
\qquad \ga(E)=\Phi(\sigma).
\end{equation}
The constant does not depend on the dimension. In~\cite{BBJ} the Gaussian perimeter is
$\sqrt{2\pi}$ times $P_\ga$, while the barycentre and the asymmetry are
normalized as here; hence, if $c$ is an admissible constant in the Main Theorem of~\cite{BBJ}, then
$c_B=\max\{1,\sqrt{2\pi}\,c\}$ is admissible in \eqref{G:eq:BBJ}.
For example, $c=80\pi^2\sqrt{2\pi}$ is admissible~\cite{BBJ}, which permits
the concrete choice $c_B=160\pi^3$. We fix one admissible $c_B$ throughout.

In what follows we denote by $B_r(c)$ the open ball of radius $r$ centred at $c$, and
$B_r=B_r(0)$; for $r\in\R$ we write $r_+=\max\{r,0\}$.

\subsection{The Sobolev space \texorpdfstring{$H^1(\Omega,\phi_n)$}{H1} and the class \texorpdfstring{$\cG_n$}{Gn}}\label{sec:sobolev}

Let $\Omega\subset\R^n$ be an open set. We will denote by $L^2(\Omega,\phi_n)$ the set of all
real measurable functions defined in $\Omega$ such that
\[
\|u\|^2_{L^2(\Omega,\phi_n)}:=\int_\Omega u^2(x)\,\phi_n(x)\dd x<+\infty.
\]
For our future purposes we need also to introduce the following weighted Sobolev space
\[
H^1(\Omega,\phi_n):=\Big\{u\in W^{1,1}_{\rm loc}(\Omega):\ (u,|\nabla u|)\in L^2(\Omega,\phi_n)\times L^2(\Omega,\phi_n)\Big\},
\]
endowed with the norm
\[
\|u\|_{H^1(\Omega,\phi_n)}=\|u\|_{L^2(\Omega,\phi_n)}+\|\nabla u\|_{L^2(\Omega,\phi_n)}.
\]
We denote by $\cD(\Omega)$ the space of the bounded, globally Lipschitz functions
$u:\overline\Omega\to\R$. 

In the sequel we need the following class of sets.

\begin{definition}\label{def:adm}
A nonempty connected open set $\Omega\subsetneq\R^n$ with locally Lipschitz boundary is in $\cG_n$ if the
following conditions are fulfilled:
\begin{enumerate}
\item[\rm(i)] $H^1(\Omega,\phi_n)$ is compactly embedded in $L^2(\Omega,\phi_n)$.
\item[\rm(ii)] The trace operator $T$
\[
T:\ u\in H^1(\Omega,\phi_n)\ \longmapsto\ u|_{\partial\Omega}\in L^2(\partial\Omega,\phi_n)
\]
is well defined, that is, the map $u\mapsto u|_{\partial\Omega}$, defined on $\cD(\Omega)$, extends to a
bounded linear operator on $H^1(\Omega,\phi_n)$.
\item[\rm(iii)] The operator $T$ is compact from
$H^1(\Omega,\phi_n)$ into $L^2(\partial\Omega,\phi_n)$.
\end{enumerate}
In (ii) and (iii) the functional space $L^2(\partial\Omega,\phi_n)$ is endowed with the norm
\[
\|u\|^2_{L^2(\partial\Omega,\phi_n)}=\int_{\partial\Omega}u^2(x)\,\phi_n(x)\dd\cH^{n-1}(x) .
\]
\end{definition}

\begin{remark}\label{rem:Sn}
Definition~\ref{def:adm} is~\cite[Definition~2.1]{CG}; here the index $n$ denotes the
dimension, and the condition $\ga(\Omega)\in(0,1)$ required there is automatically satisfied (see
below). The sets of $\cG_n$ which are used in this
paper belong to the following families (see also~\cite[Remark~2.1]{CG}):
\begin{enumerate}
\item[\rm(j)] all the bounded Lipschitz domains of $\R^n$;
\item[\rm(jj)] the half-spaces and the open slabs of $\R^n$;
\item[\rm(jjj)] the domains of $\R^n$, different from $\R^n$, with compact Lipschitz boundary;

\item[\rm(jv)] the connected open sets $\Omega\subsetneq\R^n$ with boundary of class $C^2$
satisfying a uniform interior and exterior ball condition and
$\inf_{\partial\Omega}x\cdot\nu(x)>-\infty$. For these sets the trace inequality follows from an
integration by parts with the vector field $-\chi(d)\nabla d\,\phi_n$, $d$ being the signed
distance from $\partial\Omega$ and $\chi$ a cut-off (see also~\cite[Lemma~4.6]{CL} with $G=-d$),
while the compactness of the embedding and of the trace follows from the compactness of the
embedding of $H^1(\R^n,\phi_n)$ in $L^2(\R^n,\phi_n)$ (see~\cite[Theorem~5.12.5]{Bog}) by means
of the extension by reflection across $\partial\Omega$, which is well defined in a tubular
neighbourhood of $\partial\Omega$ by the ball condition (see~\cite[Theorem~4.8]{Fe}) and is
bounded in $H^1(\cdot,\phi_n)$ because the lower bound on $x\cdot\nu$ controls the Gaussian
weight under the reflection.
\end{enumerate}
 Every $\Omega\in\cG_n$ satisfies $0<\ga(\Omega)<1$, because its complement has nonempty interior,
and has finite Gaussian perimeter, since $\Pg(\Omega)$ is the squared norm of the trace of the
constant function $1$.
\end{remark}

\subsection{Inner parallel sets}\label{sec:parallel}

Let $\Omega\subsetneq\R^n$ be a nonempty open set with locally Lipschitz boundary, and let
$d(x)=\dist(x,\partial\Omega)$, $x\in\overline\Omega$, be the distance from the boundary. As
in~\cite{BFNT,GKP}, for $s\ge0$ we consider the inner parallel sets
\[
\Omega_s=\{x\in\Omega:\ d(x)>s\},
\]
and we set
\[
L_\Omega(s)=\ga(\Omega)-\ga(\Omega_s)=\ga\big(\{x\in\Omega:\ d(x)\le s\}\big).
\]
Since $d$ is Lipschitz and $|\nabla d|=1$ a.e.\ in $\Omega$, the coarea
formula~\cite[Section~3.4]{EG} gives
\begin{equation}\label{eq:coarea}
L_\Omega(s)=\int_0^s\Big(\int_{\{d=\sigma\}}\phi_n\dd\cH^{n-1}\Big)\dd\sigma,\qquad s\ge0 .
\end{equation}
Hence $L_\Omega$ is nondecreasing and locally absolutely continuous on $[0,\infty)$, with
$L_\Omega(0)=0$ and $L_\Omega(s)\to\ga(\Omega)$ as $s\to\infty$; for a.e.\ $s>0$, $L_\Omega'(s)$ is the
Gaussian area of the level set $\{d=s\}$, which plays the role of the perimeter of the inner
parallel sets in~\cite{BFNT,GKP}. The function $L_\Omega$ enters the comparison criterion of
Section~\ref{sec:half} (Theorem~\ref{thm:layer}).

When $\Omega=\R^n\setminus F$, with $F$ closed, one has $d=d_F$ in $\Omega$ and
$\Omega_s=\R^n\setminus F^s$. Moreover $F^s=F+s\overline B_1$, and $F^s$ is convex if $F$ is. This Minkowski sum is the
structure that allows us to use Ehrhard's inequality to control $L_\Omega$.

In the Euclidean setting the parallel sets of convex bodies are handled by means of the
Steiner formula~\cite{BFNT,GKP}. In Gauss space we shall use the following known fact: for convex sets,
not necessarily bounded, the Gaussian Minkowski content coincides with the Gaussian surface area,
which is finite; see~\cite{Ball,Naz} and~\cite[Lemma~11]{Liv}.

\begin{lemma}\label{lem:mink}
Let $F\subsetneq\R^n$ be a closed convex set with nonempty interior. Then
$\Pg(F)=\int_{\partial F}\phi_n\dd\cH^{n-1}<\infty$ and
\[
\lim_{s\downarrow0}\frac{\ga(F^s)-\ga(F)}s=\Pg(F).
\]
\end{lemma}

The next lemma is the bound on the inner parallel sets which is needed in the proof of
Theorem~\ref{thm:A}; it follows from Ehrhard's inequality and from the Gaussian isoperimetric
inequality.
\begin{lemma}\label{lem:ehrhard}
Let $F\subsetneq\R^n$ be a closed convex set with $\ga(F)\ge\frac12$, let
$\Omega=\R^n\setminus F$ and $U_0=\Phi^{-1}(\ga(F))\ge0$. Then, for a.e.\ $s>0$,
\begin{equation}\label{eq:ehrhardper}
L_\Omega'(s)\ \le\ \Pg(\Omega)\,\frac{\ph(U_0+s)}{\ph(U_0)} .
\end{equation}
\end{lemma}
\begin{proof}
A convex set of positive measure has nonempty interior, so Lemma~\ref{lem:mink} applies. Let
\[
V(s)=\ga(F^s),\qquad U(s)=\Phi^{-1}(V(s)),\qquad s\ge0,
\]
so that $L_\Omega(s)=V(s)-V(0)$ and $U(0)=U_0$. Since $F$ is contained in a closed half-space,
$U$ is finite. The sets $F^s$ are closed and convex, and
$\theta F^{s_1}+(1-\theta)F^{s_2}=F^{\theta s_1+(1-\theta)s_2}$ for $\theta\in[0,1]$; hence, by
Ehrhard's inequality \eqref{eq:ehrhard}, $U$ is concave on $[0,\infty)$. By
Lemma~\ref{lem:mink}, $V'_+(0)=\Pg(F)$ and then $U'_+(0)=\Pg(F)/\ph(U_0)$, so that, by concavity,
$U'(s)\le\Pg(F)/\ph(U_0)$ for a.e.\ $s>0$. On the other hand, \eqref{eq:isopnbhd} with $A=F$
gives $U(s)\ge U_0+s\ge0$, and therefore $\ph(U(s))\le\ph(U_0+s)$, since $\ph$ is decreasing on
$[0,\infty)$; this is the only point where the assumption $\ga(F)\ge\frac12$ is used. Since
$\Pg(F)=\Pg(\Omega)$, for a.e.\ $s>0$ we get
\[
L_\Omega'(s)=V'(s)=\ph(U(s))\,U'(s)\le\Pg(\Omega)\,\frac{\ph(U_0+s)}{\ph(U_0)} .\qedhere
\]
\end{proof}

\subsection{The eigenvalue problem}\label{sec:eigen}

Let $\Omega\in\cG_n$ and let $b>0$. We finally
consider the eigenvalue problem \eqref{eq:problem} with $\beta=-b$, that is,
\begin{equation}\label{eq:problemb}
\begin{cases}
-\operatorname{div}\big(\phi_n(x)\nabla u\big)=\lambda\,\phi_n(x)\,u&\text{in }\Omega,\\[4pt]
\dfrac{\partial u}{\partial\nu}=b\,u&\text{on }\partial\Omega ,
\end{cases}
\end{equation}
where $\nu$ is the unit outer normal to $\partial\Omega$. A real number $\lambda$ and a function
$u\in H^1(\Omega,\phi_n)$, $u\not\equiv0$, are an eigenvalue and a corresponding
eigenfunction of problem \eqref{eq:problemb} if the following equality holds
\begin{equation}\label{eq:weak}
\int_\Omega\nabla u\cdot\nabla\psi\,\phi_n\dd x-b\int_{\partial\Omega}u\,\psi\,\phi_n\dd\cH^{n-1}
=\lambda\int_\Omega u\,\psi\,\phi_n\dd x,\qquad\psi\in H^1(\Omega,\phi_n).
\end{equation}
For $u\in H^1(\Omega,\phi_n)$ we set
\[
Q^\Omega_b[u]=\int_\Omega|\nabla u|^2\dd\ga-b\int_{\partial\Omega}u^2\dP,\qquad
\|u\|^2_\Omega=\int_\Omega u^2\dd\ga,
\]
and
\begin{equation}\label{eq:lambda}
\lambda_b(\Omega)=\inf\Big\{\frac{Q^\Omega_b[u]}{\|u\|^2_\Omega}:\ u\in H^1(\Omega,\phi_n),\ u\not\equiv0\Big\}.
\end{equation}
The constant function gives
\begin{equation}\label{eq:consttest}
\lambda_b(\Omega)\le-\,b\,\frac{\Pg(\Omega)}{\ga(\Omega)}<0 .
\end{equation}

By the definition of $\cG_n$, one can apply the standard theory on compact and self-adjoint operators
to problem \eqref{eq:problemb}, as in~\cite[Section~2.3]{CG}. In particular, $\lambda_b(\Omega)$ is
the smallest eigenvalue of \eqref{eq:problemb}, and any function on which the infimum in
\eqref{eq:lambda} is achieved is an eigenfunction. With respect to~\cite{CG}, where $\beta>0$, the only additional remark is that the quotient in
\eqref{eq:lambda} is bounded from below: by the compactness of the trace operator, for every
$\varepsilon>0$ there is $C_\varepsilon>0$ such that
$\int_{\partial\Omega}u^2\dP\le\varepsilon\int_\Omega|\nabla u|^2\dd\ga+C_\varepsilon\int_\Omega u^2\dd\ga$
for every $u\in H^1(\Omega,\phi_n)$. Hence the following result holds.

\begin{proposition}\label{prop:spectral}
Let $\Omega\in\cG_n$ and let $b>0$. Then the infimum in \eqref{eq:lambda} is finite, it is
attained and it is the first
eigenvalue of \eqref{eq:problemb}. Moreover, $\lambda_b(\Omega)$ is simple, its corresponding eigenfunctions are smooth in $\Omega$ and have one sign. Furthermore,
$\lambda_b(\Omega)$ is the unique eigenvalue of \eqref{eq:problemb} having a positive eigenfunction.
Finally, $\lambda_b(\Omega)$ is invariant under rotations of $\Omega$.
\end{proposition}

We conclude this section with an auxiliary result on cylinders.

\begin{lemma}\label{lem:cyl}
Let $1\le k<n$ and $E\in\cG_k$, and assume that $\Omega=E\times\R^{n-k}$ belongs to $\cG_n$. Then
$\Omega$ has the Gaussian measure and the Gaussian perimeter of $E$, and
$\lambda_b(\Omega)=\lambda_b(E)$ for every $b>0$.
\end{lemma}
\begin{proof}
Write $x=(y,z)\in\R^k\times\R^{n-k}$. Since $\phi_n(x)=\phi_k(y)\,\phi_{n-k}(z)$ and
$\partial\Omega=\partial E\times\R^{n-k}$, Fubini's theorem gives the assertions on the measure and
the perimeter. Let $w$ be a positive eigenfunction of $E$ corresponding to $\lambda_b(E)$
(Proposition~\ref{prop:spectral}) and let $v(y,z)=w(y)$. Then $v\in H^1(\Omega,\phi_n)$, its trace is $(Tw)(y)$ (by approximation of $w$ with functions of $\cD(E)$), and, again by
Fubini's theorem, $v$ satisfies \eqref{eq:weak} in $\Omega$ with $\lambda=\lambda_b(E)$, first for
$\psi\in\cD(\Omega)$ and then, by density, for every $\psi\in H^1(\Omega,\phi_n)$. Hence $v$ is a
positive eigenfunction of $\Omega$ corresponding to the eigenvalue $\lambda_b(E)$. Since, by
Proposition~\ref{prop:spectral}, $\lambda_b(\Omega)$ is the unique eigenvalue having a positive
eigenfunction, we get $\lambda_b(E)=\lambda_b(\Omega)$, as in the proof
of~\cite[Theorem~3.1]{CG}.
\end{proof}

\section{The Robin problem in a half-space and a comparison criterion}\label{sec:half}

\subsection{The first eigenfunction of a half-space}\label{sec:profile}

The half-space $S_t=\{x_1<t\}$ belongs to $\cG_n$, by Remark~\ref{rem:Sn}(jj). For $0<p\le\ph(0)$ we write
\[
\Lambda_b(p)=\lambda_b(S^-_p).
\]
As
in~\cite[Section~3]{CG}, the Gaussian product structure reduces the problem to the half-line
$(-\infty,t)$, where a first eigenfunction $w$ with eigenvalue $-\mu$ solves
\[
(\ph\,w')'=\mu\,\ph\,w\quad\text{in }(-\infty,t),\qquad w'(t)=bw(t).
\]
The functions $W_\mu$ below are positive solutions of this equation which are bounded at
$-\infty$, and the Robin condition selects $\mu=\mu_b(t)$. While the profile for positive
parameter is log-concave~\cite[Remark~3.1]{CG}, $W_\mu$ is strictly log-convex. The properties
collected in Lemma~\ref{lem:W} are classical or follow from \eqref{eq:W} by elementary
computations~\cite{DLMF}; we only indicate the proofs.
For $\mu>0$ and $x\in\R$ let
\begin{equation}\label{eq:W}
W_\mu(x)=\frac1{\Gamma(\mu)}\int_0^\infty\sigma^{\mu-1}e^{x\sigma-\sigma^2/2}\dd\sigma,\qquad q_\mu(x)=\frac{W_\mu'(x)}{W_\mu(x)} .
\end{equation}
In terms of the parabolic cylinder functions, $W_\mu(x)=e^{x^2/4}D_{-\mu}(-x)$~\cite[\S12.5]{DLMF}; we
shall only use \eqref{eq:W}.

\begin{lemma}\label{lem:W}
Let $\mu>0$.
\begin{enumerate}
\item[\rm(i)] $W_\mu$ is smooth and positive, $W_\mu'=\mu W_{\mu+1}>0$, $W_\mu''>0$ and
\begin{equation}\label{eq:ode}
(\ph\,W_\mu')'=\mu\,\ph\,W_\mu .
\end{equation}
The function $x\mapsto W_\mu(-x)$ solves the same equation.
\item[\rm(ii)] $W_\mu$ is strictly logarithmically convex: $q_\mu'=\mu+x\,q_\mu-q_\mu^2>0$ on $\R$.
\item[\rm(iii)] For $x<0$: $W_\mu(x)\le|x|^{-\mu}$ and $0<q_\mu(x)<\mu/|x|$.
\item[\rm(iv)] There are constants $0<c\le C$, which can be chosen uniformly for $\mu$ in a compact
subset of $(0,\infty)$, such that $c\,x^{\mu-1}e^{x^2/2}\le W_\mu(x)\le C\,x^{\mu-1}e^{x^2/2}$ for
$x\ge1$. Consequently, for every $b>0$ there are $c'>0$ and $x_0\ge1$, uniform for $\mu$ in a
compact subset of $(0,\infty)$, with
\[
W_\mu'(x)-b\,W_\mu(x)\ge c'\,x^{\mu}e^{x^2/2}\qquad(x\ge x_0).
\]
\item[\rm(v)] $(\mu,x)\mapsto q_\mu(x)$ is smooth on $(0,\infty)\times\R$; for every $x\in\R$ the
function $\mu\mapsto q_\mu(x)$ is strictly increasing, and
\[
\lim_{\mu\to0^+}q_\mu(x)=0,\qquad\lim_{\mu\to\infty}q_\mu(x)=+\infty .
\]
\item[\rm(vi)] Let $G_\mu=W_\mu'^2+\mu W_\mu^2$. Then $G_\mu>0$, $G_\mu'>0$, $G_\mu(x)\to0$ as
$x\to-\infty$, and
\begin{equation}\label{eq:Gidentity}
(W_\mu W_\mu'\ph)'=G_\mu\,\ph,\qquad\int_{-\infty}^xG_\mu\,\ph=(W_\mu W_\mu'\ph)(x).
\end{equation}
\end{enumerate}
\end{lemma}
\begin{proof}
(i) Differentiate \eqref{eq:W} under the integral sign, and integrate over $(0,\infty)$ the
derivative of $\sigma^\mu e^{x\sigma-\sigma^2/2}$.

(ii) By the strict Cauchy--Schwarz inequality for the measure
$\sigma^{\mu-1}e^{x\sigma-\sigma^2/2}\dd\sigma$, $W_\mu''W_\mu-W_\mu'^2>0$; then use \eqref{eq:ode}.

(iii) For $x<0$, $e^{-\sigma^2/2}\le1$ gives
$W_\mu(x)\le\Gamma(\mu)^{-1}\int_0^\infty\sigma^{\mu-1}e^{-|x|\sigma}\dd\sigma=|x|^{-\mu}$, and (ii) gives
$\mu>q_\mu^2+|x|q_\mu>|x|q_\mu$.

(iv) Write $W_\mu(x)=\Gamma(\mu)^{-1}e^{x^2/2}\int_0^\infty\sigma^{\mu-1}e^{-(\sigma-x)^2/2}\dd\sigma$ and
estimate the integral, for $x\ge1$, from below by its part over $(x,x+1)$ and from above by
splitting it at $\sigma=x/2$; cf.~\cite[\S12.9]{DLMF}. The second assertion follows from
$W_\mu'=\mu W_{\mu+1}$.

(v) Smoothness follows from \eqref{eq:W}. For $\varrho,\eta>0$, \eqref{eq:ode} gives
$\big(\ph(W_\varrho'W_\eta-W_\varrho W_\eta')\big)'=(\varrho-\eta)\,\ph\,W_\varrho W_\eta$, and the bracket tends to $0$
at $-\infty$ by (iii). Hence
\[
q_\varrho(x)-q_\eta(x)=(\varrho-\eta)\,\frac{\int_{-\infty}^x\ph\,W_\varrho W_\eta}{\ph(x)W_\varrho(x)W_\eta(x)} ,
\]
which gives the monotonicity in $\mu$. As $\mu\downarrow0$,
$W_\mu(x)\to1$ (split the integral in \eqref{eq:W} at $\sigma=1$ and use $\mu\Gamma(\mu)\to1$) and
$W_\mu'(x)=\mu W_{\mu+1}(x)\to0$. Finally, \eqref{eq:ode} and $W_\mu''=\mu W_{\mu+1}'$ give
$q_{\mu+1}(x)=x+\mu/q_\mu(x)$, which is incompatible with a bound $q_\mu(x)\le L$ for all $\mu$;
since $\mu\mapsto q_\mu(x)$ is increasing, $q_\mu(x)\to+\infty$.

(vi) By \eqref{eq:ode}, $(W W'\ph)'=W'^2\ph+W(\ph\,W')'=G\,\ph$, and $G'=2W'(W''+\mu W)>0$; the limits
at $-\infty$ follow from (iii) and $W'=\mu W_{\mu+1}$.
\end{proof}

\begin{theorem}\label{thm:halfspace}
Let $n\ge1$, $t\in\R$ and $b>0$. There is a unique $\mu=\mu_b(t)>0$ such that
\begin{equation}\label{eq:mub}
q_\mu(t)=b,
\end{equation}
and $\lambda_b(S_t)=-\mu_b(t)$. The function $w(x)=W_\mu(x_1)$ belongs to $\cD(S_t)$, attains the
infimum in \eqref{eq:lambda} and solves \eqref{eq:problemb} in $S_t$. Moreover
\begin{equation}\label{eq:halfbounds}
\lambda_b(S_t)<-b^2+b\,t\qquad\text{and}\qquad\lambda_b(S_t)<-\,b\,\frac{\ph(t)}{\Phi(t)} .
\end{equation}
\end{theorem}
\begin{proof}
By Lemma~\ref{lem:W}(v), $\mu\mapsto q_\mu(t)$ is a continuous increasing bijection of $(0,\infty)$
onto itself, which gives \eqref{eq:mub}. Let $n=1$ and $\mu=\mu_b(t)$. By Lemma~\ref{lem:W}(i),
$W_\mu$ and $W_\mu'=\mu W_{\mu+1}$ are positive and increasing, hence bounded on $(-\infty,t]$, so
that $W_\mu\in\cD(S_t)$. By \eqref{eq:ode}, \eqref{eq:mub} and an integration by parts, $W_\mu$
satisfies \eqref{eq:weak} in $S_t=(-\infty,t)$ with $\lambda=-\mu$; the boundary term at $-\infty$
vanishes along a suitable sequence, because $W_\mu'$ is bounded and $\psi^2\ph$ is integrable. Thus
$W_\mu$ is a positive eigenfunction corresponding to the eigenvalue $-\mu$, and
Proposition~\ref{prop:spectral} gives $\lambda_b(S_t)=-\mu$, as in~\cite[Section~3]{CG}. The case
$n\ge2$ follows from Lemma~\ref{lem:cyl} and its proof. The first bound in \eqref{eq:halfbounds} is
$q_\mu'(t)=\mu+tb-b^2>0$ (Lemma~\ref{lem:W}(ii)). The second is \eqref{eq:consttest}, where the
inequality is strict because the constant functions are not eigenfunctions of \eqref{eq:problemb}.
\end{proof}

We collect some further properties of the first eigenfunction and of the first eigenvalue of a
half-space; the estimates for the normalized eigenfunction will be used in the proof of
Theorem~\ref{thm:F}.

Let $t\in\R$, $b>0$ and $\mu=\mu_b(t)$, and let
\[
\Ut{}(x)=\frac{W_\mu(x)}{W_\mu(t)},\qquad x\le t,
\]
be the first eigenfunction of the half-line $(-\infty,t)$ normalized by $\Ut{}(t)=1$
(Theorem~\ref{thm:halfspace}); it satisfies
\begin{equation}\label{G:eq:Uequation}
(\ph\,\Ut{}')'=\mu\,\ph\,\Ut{},\qquad\Ut{}'(t)=b .
\end{equation}

\begin{lemma}\label{G:lem:U}
Let $t\in\R$, $b>0$ and $\mu=\mu_b(t)$. For every $x\le t$,
\begin{equation}\label{G:eq:Uprime}
0<\Ut{}'(x)\le b\,\Ut{}(x),\qquad 0<\Ut{}(x)\le1,
\qquad 0\le1-\Ut{}(x)^2\le2b(t-x).
\end{equation}
Moreover
\begin{equation}\label{G:eq:Ulower}
\Ut{}(x)\ge e^{-b(t+1)_+}\min\{1,|x|^{-\mu}\},\qquad x\le t,
\end{equation}
where the minimum at zero is interpreted as one. Finally
\begin{equation}\label{G:eq:fluxU}
(\ph \Ut{}\Ut{}')'=\ph\big((\Ut{}')^2+\mu \Ut{}^2\big),
\qquad \ph(x)\Ut{}(x)\Ut{}'(x)\longrightarrow0\quad(x\to-\infty).
\end{equation}
\end{lemma}
\begin{proof}
By Theorem~\ref{thm:halfspace}, $\Ut{}'/\Ut{}=q_\mu$, which is positive and increasing with
$q_\mu(t)=b$ (Lemma~\ref{lem:W}(ii)); hence $0<\Ut{}'\le b\,\Ut{}$ and $\Ut{}\le1$ on $(-\infty,t]$.
Integrating $q_\mu\le b$ gives $\Ut{}(x)\ge e^{-b(t-x)}$, hence $1-\Ut{}^2\le1-e^{-2b(t-x)}\le2b(t-x)$.

For $y<0$, $q_\mu(y)\le\mu/|y|$ by Lemma~\ref{lem:W}(iii). If $t\ge-1$: for $x\le-1$, integrating
$q_\mu\le\mu/|y|$ on $(x,-1)$ and $q_\mu\le b$ on $(-1,t)$ gives
$\ln\Ut{}(x)\ge-\mu\ln|x|-b(t+1)$; for $-1<x\le t$, $\ln\Ut{}(x)\ge-b(t-x)\ge-b(t+1)$. If $t<-1$:
integrating $q_\mu\le\mu/|y|$ on $(x,t)$ gives $\Ut{}(x)\ge(|t|/|x|)^\mu\ge|x|^{-\mu}$. This is
\eqref{G:eq:Ulower}. Finally \eqref{G:eq:fluxU} is \eqref{eq:Gidentity}, and the limit follows from
Lemma~\ref{lem:W}(iii).
\end{proof}

For positive Robin parameter the first eigenvalue is nonincreasing as the
half-space grows~\cite[Proposition~3.2]{CG}. For $\beta=-b<0$ it is strictly
increasing.

\begin{proposition}\label{prop:halfmono}
For every $b>0$ the function $t\mapsto\lambda_b(S_t)$ is strictly increasing on $\R$.
In particular $\lambda_b(S^+_p)>\lambda_b(S^-_p)$ for $0<p<\ph(0)$, and $p\mapsto\Lambda_b(p)$ is strictly increasing on $(0,\ph(0)]$.
\end{proposition}
\begin{proof}
By Lemma~\ref{lem:W}(ii),(v), $q_\mu(t)$ is strictly increasing both in $t$ and in $\mu$. Hence
the solution $\mu_b(t)$ of \eqref{eq:mub} is strictly decreasing in $t$, and
$\lambda_b(S_t)=-\mu_b(t)$ is strictly increasing by Theorem~\ref{thm:halfspace}. The last assertions follow from
$S^\pm_p=S_{\pm\sigma_p}$ and from the fact that $\sigma_p$ decreases with $p$.
\end{proof}

The small-parameter comparisons also require a lower bound. For $t\in\R$ and $m=\Phi(t)$ we set
\begin{equation}\label{eq:gK}
g(m)=\ph(t),\qquad \ell=\frac{g(m)}m,\qquad K=2+\ell ;
\end{equation}
these constants depend only on $m$.

\begin{lemma}\label{G:lem:halfbound}
Let $t\in\R$, $m=\Phi(t)$ and $b>0$, with $g(m)$, $\ell$, $K$ as in \eqref{eq:gK}. If $bK<1$, then
\begin{equation}\label{G:eq:halflambda}
-\frac{b\ell}{1-bK}\le \lambda_b(S_t).
\end{equation}
\end{lemma}
\begin{proof}
By Theorem~\ref{thm:halfspace} it is enough to consider $n=1$, and the first eigenfunction $v$
of $S_t=(-\infty,t)$ with Gaussian $L^2$ norm one is a bounded Lipschitz function on $(-\infty,t]$.
Write
\[
v=c+w,\qquad c=\frac1m\int_{-\infty}^tv\dd\ga_1,
\qquad \int_{-\infty}^tw\dd\ga_1=0.
\]
Then $c^2\le1/m$. The Gaussian Poincar\'e inequality on a half-line gives
\begin{equation}\label{G:eq:poincare}
\int_{-\infty}^tw^2\dd\ga_1\le
\int_{-\infty}^t|w'|^2\dd\ga_1.
\end{equation}
This follows from the Brascamp--Lieb inequality~\cite{BL}, applied to the bounded Lipschitz function which is equal to $w$ on
$(-\infty,t]$ and to $w(t)$ on $(t,\infty)$, and to the probability measures
with density proportional to $e^{-x^2/2-k(x-t)_+^3}$, by letting $k\to\infty$.

Integration of $(w^2\Phi)'$ gives
\[
m w(t)^2=2\int_{-\infty}^tww'\Phi\dd x+
\int_{-\infty}^tw^2\dd\ga_1.
\]
The ratio $\Phi/\ph$ is increasing, because
\[
\left(\frac\Phi\ph\right)'=1+x\frac\Phi\ph>0.
\]
Indeed $x\Phi(x)+\ph(x)=\int_{-\infty}^x(x-z)\ph(z)\dd z>0$.
Consequently $\Phi(x)\le(m/g(m))\ph(x)$ for $x\le t$. Young's inequality and~\eqref{G:eq:poincare} yield
\[
g(m)\,w(t)^2\le(1+\ell)\int w^2\dd\ga_1+
\int|w'|^2\dd\ga_1
\le K\int|w'|^2\dd\ga_1.
\]
For a bounded Lipschitz function $w$ on $(-\infty,t]$ the boundary term at $-\infty$ vanishes, so these calculations are justified.

Using $v(t)^2\le(1+\varepsilon)c^2+(1+\varepsilon^{-1})w(t)^2$ and choosing $\varepsilon=bK/(1-bK)$ gives
\[
\int|v'|^2\dd\ga_1-b\,g(m)\,v(t)^2\ge
-\frac{b\,g(m)}{m(1-bK)}.
\]
The left-hand side is equal to $\lambda_b(S_t)$, and $g(m)/m=\ell$; this is \eqref{G:eq:halflambda}.
\end{proof}

We now compare the half-line with a distant truncation of the same Gaussian measure;
this comparison produces the slab counterexamples of Section~\ref{sec:measure}.

Let $m\in(0,1)$ and $t=\Phi^{-1}(m)$. For $\alpha<\Phi^{-1}(1-m)$ let $t_\alpha>t$ be defined by
\[
\Phi(t_\alpha)-\Phi(\alpha)=m,\qquad J_\alpha=(\alpha,t_\alpha),\qquad\ga_1(J_\alpha)=m .
\]
Thus $J_\alpha$ is a truncation of $S_t$ with the lost Gaussian measure restored by
moving the right endpoint, and $t_\alpha\downarrow t$ as $\alpha\to-\infty$. Being a bounded
interval, $J_\alpha$ belongs to $\cG_1$ by Remark~\ref{rem:Sn}(j).

\begin{theorem}\label{thm:far}
Let $m\in(0,1)$, $t=\Phi^{-1}(m)$ and $b>0$ be such that
\begin{equation}\label{eq:mularge}
\lambda_b(S_t)<-\tfrac12 .
\end{equation}
Then there is $\alpha_0<\Phi^{-1}(1-m)$ such that $\lambda_b(J_\alpha)>\lambda_b(S_t)$ for every $\alpha\le\alpha_0$.
Condition \eqref{eq:mularge} holds whenever
$b\ge\min\big\{m/(2\ph(t)),\ (t+\sqrt{t^2+2})/2\big\}$.
\end{theorem}
\begin{proof}
The last assertion follows from \eqref{eq:halfbounds}: $\lambda_b(S_t)<-b\ph(t)/m$ and
$\lambda_b(S_t)<-b^2+bt$.

Let $\mu=\mu_b(t)>\frac12$ and $\mathcal M=[\frac12(\frac12+\mu),\mu]$, a compact subset of
$(\frac12,\infty)$. By Lemma~\ref{lem:W}(ii),(v) the numbers
\[
\begin{aligned}
c_x&=\min\big\{q_\varrho'(x):\ x\in[t,t+1],\ \varrho\in\mathcal M\big\}>0,\\
c_\varrho&=\max\big\{\partial_\varrho q_\varrho(x):\ x\in[t,t+1],\ \varrho\in\mathcal M\big\}\in(0,\infty)
\end{aligned}
\]
are well defined. In what follows $\alpha\le-1$ is so negative that $r=t_\alpha\le t+1$;
$c,C$ denote positive constants independent of $\alpha$ and of $\varrho\in\mathcal M$. By the mean value
theorem $r-t=\Phi(\alpha)/\ph(\xi)$ for some $\xi\in(t,r)$, and by the elementary bound
$\Phi(\alpha)\ge\ph(\alpha)|\alpha|/(1+\alpha^2)$,
\begin{equation}\label{eq:gain}
r-t\ \ge\ \frac{\Phi(\alpha)}{\ph(0)}\ \ge\ c\,\frac{\ph(\alpha)}{|\alpha|} .
\end{equation}

\emph{Choice of $\varrho$.} Let $\delta=c_x(r-t)/(2c_\varrho)$ and $\varrho=\mu-\delta$; for $\alpha$ very negative,
$\varrho\in\mathcal M$. Since $q_\mu(t)=b$,
\begin{equation}\label{eq:marg}
q_\varrho(r)-b=\big(q_\varrho(r)-q_\varrho(t)\big)-\big(q_\mu(t)-q_\varrho(t)\big)\ge c_x(r-t)-c_\varrho\delta=\tfrac{c_x}2(r-t).
\end{equation}

\emph{Choice of $\psi$.} Let $\psi(x)=W_\varrho(x)+B\,W_\varrho(-x)$ with $B>0$; by Lemma~\ref{lem:W}(i),
$\psi>0$ and $(\ph\,\psi')'=\varrho\,\ph\,\psi$. Choose
\[
B=\frac{W_\varrho'(\alpha)+b\,W_\varrho(\alpha)}{W_\varrho'(|\alpha|)-b\,W_\varrho(|\alpha|)},
\]
which is positive for $|\alpha|$ large and is exactly the condition $\psi'(\alpha)=-b\,\psi(\alpha)$. By
Lemma~\ref{lem:W}(iii) the numerator is at most $(\varrho+b)|\alpha|^{-\varrho}$, and by
Lemma~\ref{lem:W}(iv) the denominator is at least $c|\alpha|^\varrho e^{\alpha^2/2}$; hence
\begin{equation}\label{eq:Bbound}
B\le C\,|\alpha|^{-2\varrho}\,\ph(\alpha).
\end{equation}

\emph{The condition at $r$.} The inequality $\psi'(r)\ge b\,\psi(r)$ is equivalent to
\[
W_\varrho(r)\big(q_\varrho(r)-b\big)\ \ge\ B\,\big(W_\varrho'(-r)+b\,W_\varrho(-r)\big).
\]
By \eqref{eq:marg} and \eqref{eq:gain} the left-hand side is at least $c\,\ph(\alpha)/|\alpha|$, since
$W_\varrho(r)$ is bounded below on $[t,t+1]\times\mathcal M$; by \eqref{eq:Bbound} the right-hand side
is at most $C|\alpha|^{-2\varrho}\ph(\alpha)$. The condition therefore holds as soon as
$|\alpha|^{2\varrho-1}\ge C/c$, which is true for $\alpha$ very negative because
$2\varrho-1\ge\mu-\frac12>0$.

\emph{Conclusion.} For such $\alpha$ the positive function $\psi$ satisfies
$(\ph\,\psi')'=\varrho\,\ph\,\psi$ in $J_\alpha$, $\psi'(\alpha)=-b\,\psi(\alpha)$ and
$\psi'(r)\ge b\,\psi(r)$. Let $u$ be a positive eigenfunction of $J_\alpha$ corresponding to
$\lambda=\lambda_b(J_\alpha)$, so that $(\ph\,u')'=-\lambda\,\ph\,u$ in $J_\alpha$,
$u'(\alpha)=-b\,u(\alpha)$ and $u'(r)=b\,u(r)$. Integrating by parts,
\[
(\lambda+\varrho)\int_{J_\alpha}u\,\psi\,\ph\dd x=\Big[\ph\,\big(u\,\psi'-u'\,\psi\big)\Big]_\alpha^r
=\ph(r)\,u(r)\,\big(\psi'(r)-b\,\psi(r)\big)\ge0 .
\]
This is Barta's inequality for the Robin problem (see~\cite{Ba} and~\cite[Theorem~3.1]{LW}), and
it gives
\[
\lambda_b(J_\alpha)\ge-\varrho=-\mu+\delta>\lambda_b(S_t).\qedhere
\]
\end{proof}
Theorem~\ref{thm:far} applies when $\lambda_b(S_t)<-1/2$. For $m=1/2$
this is equivalent to $b>q_{1/2}(0)=\sqrt2\,\Gamma(3/4)/\Gamma(1/4)\approx0.478$.
The optimal range of $b$ for the
comparison in Theorem~\ref{thm:F} remains open.

\subsection{A comparison criterion}\label{sec:criterion}

As in the method of parallel coordinates of Payne and Weinberger~\cite{PW}, used for negative
Robin parameters in~\cite{FK,KL1,KL2,BFNT,GKP}, we transplant the first eigenfunction $W_\mu(x_1)$ of
a half-space on the level sets of the distance function $d$ of Section~\ref{sec:parallel};
in~\cite[Section~4]{CG}
the comparison is made instead on the level sets of a first eigenfunction of $\Omega$. For the
half-space $S_{-\tau}$, the distance from the boundary is $d(x)=-\tau-x_1$, so
\[
L_{S_{-\tau}}(s)=\Phi(-\tau)-\Phi(-\tau-s)=\int_0^s\ph(\tau+\sigma)\dd\sigma .
\]

\begin{theorem}\label{thm:layer}
Let $\Omega\subsetneq\R^n$ be a nonempty open set with locally Lipschitz boundary and finite
Gaussian perimeter, $\tau\in\R$, $b>0$, $\mu=\mu_b(-\tau)=-\lambda_b(S_{-\tau})$, and
\[
\psi(x)=W_\mu\big(-\tau-d(x)\big),\qquad x\in\overline\Omega .
\]
\begin{enumerate}
\item[\rm(i)] $\psi\in\cD(\Omega)$, so that $Q^\Omega_b[\psi]$ is well defined, and, with $\widetilde G(s)=G_\mu(-\tau-s)$,
$G_\mu=W_\mu'^2+\mu W_\mu^2$,
\begin{equation}\label{eq:webid}
Q^\Omega_b[\psi]+\mu\,\|\psi\|^2_\Omega=\int_0^\infty\big(-\widetilde G'(s)\big)\Big[L_\Omega(s)-\frac{\Pg(\Omega)}{\ph(\tau)}\,L_{S_{-\tau}}(s)\Big]\dd s,\qquad -\widetilde G'>0 .
\end{equation}
\item[\rm(ii)] If
\begin{equation}\label{eq:Lcond}
L_\Omega(s)\ \le\ \frac{\Pg(\Omega)}{\ph(\tau)}\,\Big[\Phi(-\tau)-\Phi(-\tau-s)\Big]\qquad\text{for all }s>0,
\end{equation}
then $Q^\Omega_b[\psi]+\mu\|\psi\|^2_\Omega\le0$; hence, if $\Omega\in\cG_n$,
$\lambda_b(\Omega)\le\lambda_b(S_{-\tau})$. Since
\eqref{eq:Lcond} does not involve $b$, this holds for every $b>0$.
Condition \eqref{eq:Lcond} holds, in particular, if
$L_\Omega'(s)\le\Pg(\Omega)\,\ph(\tau+s)/\ph(\tau)$ for a.e.\ $s>0$.
\item[\rm(iii)] Let $\tau=-\Phi^{-1}(\ga(\Omega))$, so that
$S_{-\tau}=\Omega^\sharp$ and $\ph(\tau)=g(\ga(\Omega))$, and assume \eqref{eq:Lcond}. If
$Q^\Omega_b[\psi]+\mu\|\psi\|^2_\Omega=0$ for one $b>0$, in particular if $\Omega\in\cG_n$ and
$\lambda_b(\Omega)=\lambda_b(\Omega^\sharp)$ for one $b>0$, then $\Omega$ is a half-space.
\end{enumerate}
\end{theorem}
\begin{proof}
(i) \emph{Admissibility.} The function $d$ is $1$-Lipschitz, and $W=W_\mu$ is positive and
increasing with $W'$ increasing; so $0<\psi\le W(-\tau)$ and $|\nabla\psi|\le W'(-\tau)$ a.e.: $\psi$ is
bounded and Lipschitz on $\overline\Omega$, with $\psi=W(-\tau)$ on $\partial\Omega$.

\emph{The identity.} Since $|\nabla d|=1$ a.e.\ in $\Omega$, $|\nabla\psi|^2+\mu\psi^2=\widetilde G(d)$ a.e.\ in
$\Omega$. By Lemma~\ref{lem:W}(vi), $\widetilde G$ is positive and decreasing with $\widetilde G(s)\to0$ as $s\to\infty$.
Hence, by the coarea formula \eqref{eq:coarea} and an integration by parts,
\[
\int_\Omega\big(|\nabla\psi|^2+\mu\psi^2\big)\dd\ga=\int_0^\infty\widetilde G(s)\,L_\Omega'(s)\dd s
=\int_0^\infty\big(-\widetilde G'(s)\big)\,L_\Omega(s)\dd s .
\]
For the half-space, $L_{S_{-\tau}}'(s)=\ph(\tau+s)$ and, by \eqref{eq:Gidentity},
\[
\int_0^\infty(-\widetilde G')\,L_{S_{-\tau}}\dd s=\int_0^\infty G_\mu(-\tau-s)\,\ph(\tau+s)\dd s=\int_{-\infty}^{-\tau}G_\mu\,\ph=(WW'\ph)(-\tau).
\]
The Robin term is $b\int_{\partial\Omega}\psi^2\dP=b\,W(-\tau)^2\,\Pg(\Omega)=\Pg(\Omega)\,(WW')(-\tau)$,
because $q_\mu(-\tau)=b$ by \eqref{eq:mub}. Subtracting, we get \eqref{eq:webid}.

(ii) follows from (i) and from the definition \eqref{eq:lambda}. If $L_\Omega'(s)\le\Pg(\Omega)\ph(\tau+s)/\ph(\tau)$
a.e., integrate on $(0,s)$, recalling that $L_\Omega$ is absolutely continuous.

(iii) If $\lambda_b(\Omega)=-\mu$, the variational definition gives
$Q^\Omega_b[\psi]+\mu\|\psi\|^2_\Omega\ge0$, and (ii) gives the reverse inequality.
Whenever $Q^\Omega_b[\psi]+\mu\|\psi\|^2_\Omega=0$, the integral in \eqref{eq:webid} vanishes. The bracket is nonpositive and continuous and
$-\widetilde G'>0$; therefore $L_\Omega=c_\Omega\,L_{\Omega^\sharp}$ on $(0,\infty)$, with
$c_\Omega=\Pg(\Omega)/g(\ga(\Omega))$. Letting $s\to\infty$, $\ga(\Omega)=c_\Omega\,\ga(\Omega)$,
i.e.\ $\Pg(\Omega)=g(\ga(\Omega))$, and $\Omega$ is a half-space by the equality case of
\eqref{eq:isop}.
\end{proof}

\section{Fixed Gaussian measure}\label{sec:measure}

\subsection{Proof and sharpness of \texorpdfstring{Theorem~\ref{thm:A}}{Theorem 1.2}}

\begin{proof}[Proof of Theorem~\ref{thm:A}]
Set $U_0=\Phi^{-1}(\ga(F))\ge0$, so that $\Omega^\sharp=S_{-U_0}$.
By Lemma~\ref{lem:ehrhard},
$L_\Omega'(s)\le\Pg(\Omega)\ph(U_0+s)/\ph(U_0)$ for a.e.\ $s>0$, and integrating we get
\eqref{eq:Lcond} with $\tau=U_0$.

For $b>0$, set $\mu=-\lambda_b(\Omega^\sharp)$ and $\psi=W_\mu(-U_0-d_F)$.
Theorem~\ref{thm:layer}(ii) yields
\begin{equation}\label{eq:shifted}
Q^\Omega_b[\psi]+\mu\,\|\psi\|^2_\Omega\le0,
\end{equation}
hence $\lambda_b(\Omega)\le-\mu=\lambda_b(\Omega^\sharp)$. By Theorem~\ref{thm:layer}(iii),
equality in \eqref{eq:shifted} for one $b>0$, in particular
$\lambda_b(\Omega)=\lambda_b(\Omega^\sharp)$, forces $\Omega$ to be a half-space.
\end{proof}

\begin{remark}\label{rem:class}
By Remark~\ref{rem:Sn}(jjj), the assumption $\Omega\in\cG_n$ of Theorem~\ref{thm:A} is satisfied
whenever $F$ is bounded and $n\ge2$: for instance, for the complements of closed balls, ellipsoids
and bounded convex polytopes of Gaussian measure at least $\frac12$, without any symmetry
assumption. It is also satisfied when $F$ is a closed half-space (Remark~\ref{rem:Sn}(jj)). For other unbounded convex sets $F$ it
has to be verified. Since the sets of $\cG_n$ are connected,
the case in which $F$ is a closed slab is excluded; then $\Omega$ is the union of two disjoint
half-spaces, each of which has first eigenvalue smaller than $\lambda_b(\Omega^\sharp)$ for every
$b>0$ by Proposition~\ref{prop:halfmono}, without any restriction on $\ga(F)$.
\end{remark}

Taking products of the intervals $J_\alpha$ of Theorem~\ref{thm:far} with $\R^{n-1}$ gives the
slab counterexamples.
They are the Gaussian counterpart of the spherical shells of Freitas and
Krej\v{c}i\v{r}\'ik~\cite{FK}, whose first eigenvalue is larger than that of the ball of the same
volume when the Robin parameter is large: a slab is obtained from a half-space by removing a distant
half-space and restoring the Gaussian measure by a translation of the boundary.

\begin{proposition}\label{prop:far}
Let $n\ge1$, $m\in(0,1)$, $t=\Phi^{-1}(m)$ and let $b$ satisfy \eqref{eq:mularge}. There is
$\alpha_0=\alpha_0(m,b)$ such that, for every $\alpha\le\alpha_0$, the slab $\Omega_\alpha=J_\alpha\times\R^{n-1}$ (for $n=1$, $\Omega_\alpha=J_\alpha$)
belongs to $\cG_n$, has Gaussian measure $m$, and
\[
\lambda_b(\Omega_\alpha)>\lambda_b(S_t)=\lambda_b(\Omega_\alpha^\sharp).
\]
\begin{enumerate}
\item[\rm(i)] Hence, in every dimension and for every $m\in(0,1)$, the half-space is not a maximizer of
$\lambda_b$ among the sets of $\cG_n$ of Gaussian measure $m$ when $\lambda_b(S_t)<-\frac12$.
\item[\rm(ii)] If $m<\frac12$ and $\Phi(\alpha)\le\frac12-m$, the component
$\{x_1\ge{t_\alpha}\}$ of $\R^n\setminus\Omega_\alpha$ is a half-space, hence convex, of measure
$1-m-\Phi(\alpha)\ge\frac12$. Thus the conclusion of Theorem~\ref{thm:A} fails for sets
whose complement has a convex component of measure at least $\frac12$, the other component being
the half-space $\{x_1\le\alpha\}$.
\end{enumerate}
\end{proposition}
\begin{proof}
Since $J_\alpha\in\cG_1$ and the slab $\Omega_\alpha$ belongs to $\cG_n$ by
Remark~\ref{rem:Sn}(jj), all the assertions follow from Lemma~\ref{lem:cyl} and
Theorem~\ref{thm:far}.
\end{proof}

Also when the complement is convex, some lower bound on its measure is necessary.

\begin{proposition}\label{prop:smallball}
Let $n\ge2$, $\varepsilon>0$, $\Omega_\varepsilon=\R^n\setminus\overline B_\varepsilon$, where
$B_\varepsilon$ is the ball of radius $\varepsilon$ centred at the origin, and
$t=\Phi^{-1}(\ga(\Omega_\varepsilon))$, so that $\Omega_\varepsilon^\sharp=S_t$. If
\begin{equation}\label{eq:smallballcond}
\frac{n-1}{\varepsilon}-\varepsilon>t,
\end{equation}
then there is $b_0<\infty$ such that
\[
\lambda_b(\Omega_\varepsilon)\ \ge\ -b^2+b\,t\ >\ \lambda_b(S_t)\qquad\text{for all }b\ge b_0 .
\]
Condition \eqref{eq:smallballcond} holds for all sufficiently small $\varepsilon$.
\end{proposition}
\begin{proof}
The set $\Omega_\varepsilon$ has compact smooth boundary, hence $\Omega_\varepsilon\in\cG_n$ by
Remark~\ref{rem:Sn}(jjj).
Let $h(r)=(n-1)/r-r$ and take $k(r)=(1-(r-\varepsilon)^2)_+$ for $r\ge\varepsilon$,
extended by the same formula near $\varepsilon$. Set
$\psi(x)=\exp(-b\int_\varepsilon^{|x|}k(r)\,\dd r)$. Since $k$ is Lipschitz and vanishes for $r\ge\varepsilon+1$, $\psi$ is a positive $C^{1,1}$
function, constant for $|x|\ge\varepsilon+1$, and $|\nabla\psi|/\psi=b\,k$ is bounded.
Since $k(\varepsilon)=1$, it satisfies $\partial_\nu\psi=b\psi$ on the boundary.
Writing $r=|x|$, we have
\[
\frac{\operatorname{div}(\phi_n\nabla\psi)}{\phi_n\,\psi}
=b^2 k(r)^2+b A(r),\qquad A=-k'-kh,
\]
which is bounded on $\Omega_\varepsilon$.
At $r=\varepsilon$ we have $A(\varepsilon)=-h(\varepsilon)<-t$. Hence
$A\le-t$ in a short interval $[\varepsilon,\varepsilon+\delta]$, and there the
expression is at most $b^2-bt$. On the rest of the exterior, $A$ is bounded
and $k\le 1-\delta^2<1$ (take $0<\delta<1$), so the same upper bound holds for
all sufficiently large $b$. Hence $\operatorname{div}(\phi_n\nabla\psi)\le(b^2-bt)\,\phi_n\,\psi$
in $\Omega_\varepsilon$ and $\partial_\nu\psi=b\,\psi$ on $\partial\Omega_\varepsilon$, and Barta's
inequality for the Robin problem (see~\cite{Ba} and~\cite[Theorem~3.1]{LW}) gives
$\lambda_b(\Omega_\varepsilon)\ge-b^2+bt$. Indeed, for $u\in\cD(\Omega_\varepsilon)$ and $v=u/\psi$,
integrating the identity
$|\nabla u|^2=\psi^2|\nabla v|^2+\nabla(u^2/\psi)\cdot\nabla\psi$ with respect to $\ga$ and
applying the divergence theorem to the vector field $(u^2/\psi)\,\phi_n\nabla\psi$, which vanishes
for $|x|\ge\varepsilon+1$, we get
\[
\int_{\Omega_\varepsilon}|\nabla u|^2\dd\ga\ \ge\ b\int_{\partial\Omega_\varepsilon}u^2\dP-(b^2-bt)\int_{\Omega_\varepsilon}u^2\dd\ga ,
\]
and the claim follows by density. Moreover, $-b^2+bt>\lambda_b(S_t)$ by \eqref{eq:halfbounds}.

Finally, $\ga(B_\varepsilon)\ge\theta_n\,\varepsilon^n$ for $\varepsilon\le1$, with $\theta_n>0$, and
$\ga(B_\varepsilon)=1-\Phi(t)\le e^{-t^2/2}$ when $t\ge0$, so that
$t\le\sqrt{2n\ln(1/\varepsilon)+C_n}$, which is smaller than $\frac{n-1}\varepsilon-\varepsilon$ for
$\varepsilon$ small.
\end{proof}

To quantify the measure restriction, for each $n\ge1$ let $m_0(n)$ be the infimum of the thresholds $m\in(0,\frac12]$
for which the inequality $\lambda_b(\R^n\setminus F)\le\lambda_b((\R^n\setminus F)^\sharp)$ of Theorem~\ref{thm:A} holds for every closed convex
set $F\subsetneq\R^n$ with $\R^n\setminus F\in\cG_n$ and $\ga(F)\ge m$ and every $b>0$.

\begin{theorem}\label{thm:uniform-threshold}
One has $m_0(1)=0$ and $0<m_0(n)\le\frac12$ for $n\ge2$.
Moreover,
\[
\lim_{n\to\infty}m_0(n)=\frac12.
\]
\end{theorem}

\begin{proof}
In dimension one, a closed convex set $F\subsetneq\R$ with $\R\setminus F\in\cG_1$
is a closed half-line, because its complement is connected; its complement is a half-line, for which the inequality is an
equality. Hence $m_0(1)=0$.

The bound $m_0(n)\le\frac12$ is
Theorem~\ref{thm:A}, and $m_0(n)\ge\ga(\overline B_\varepsilon)>0$ for $n\ge2$ by
Proposition~\ref{prop:smallball}, applied with $\varepsilon$ small.

\emph{Limit as $n\to\infty$.}
For fixed $z<0$, put $r_n=\sqrt n+z/\sqrt2$ for $n$ large and
$t_n=\Phi^{-1}(1-\ga_n(B_{r_n}))$. By the central limit theorem for $\chi_n^2$, in which the distribution functions converge
uniformly, and since $(r_n^2-n)/\sqrt{2n}\to z$, we get $\ga_n(B_{r_n})\to\Phi(z)$ and $t_n\to-z$.
On the other hand,
\[
\frac{n-1}{r_n}-r_n\longrightarrow-\sqrt2\,z>-z.
\]
Hence \eqref{eq:smallballcond} holds for large $n$ with $\varepsilon=r_n$ and $t=t_n$, and
Proposition~\ref{prop:smallball} gives $m_0(n)\ge\ga_n(B_{r_n})$. It follows that $\liminf_{n\to\infty}m_0(n)\ge\Phi(z)$ for
every $z<0$. Let $z\uparrow0$ and use $m_0(n)\le\frac12$ from Theorem~\ref{thm:A}.
\end{proof}

\subsection{Arbitrary sets and small Robin parameters}\label{sec:smallb}

In this subsection we prove Theorem~\ref{thm:F}. It is enough to consider $n\ge2$: if
$E\in\cG_1$, then $E$ is a half-line or a bounded interval, so that $E\times\R$ is a half-plane or a
slab and belongs to $\cG_2$ by Remark~\ref{rem:Sn}(jj); by Lemma~\ref{lem:cyl}, it has the Gaussian measure and the first eigenvalue of
$E$; moreover, $\lambda_b(S_t)$ does not depend on the dimension (Theorem~\ref{thm:halfspace}), and
$E\times\R$ is a half-plane only if $E$ is a half-line.

Throughout this section $n\ge2$, $m\in(0,1)$ and $t=\Phi^{-1}(m)$ are fixed,
$x=(x_1,x')\in\R\times\R^{n-1}$, and $\Omega$ denotes a \emph{competitor}, that is, a set of $\cG_n$
with $\ga(\Omega)=m$, so that $\Omega^\sharp=S_t$. Moreover, $\mu=\mu_b(t)$, $\Ut{}$ is the normalized
eigenfunction of Lemma~\ref{G:lem:U}, and $g(m)$, $\ell$, $K$ are the constants in \eqref{eq:gK}. We
shall prove \eqref{comp} for $0<b\le b_*(m)$, with equality only for half-spaces, where $b_*(m)$ is
defined in \eqref{G:eq:bstar}. Throughout, $b>0$ satisfies the smallness conditions
\begin{equation*}\tag{S}\label{G:eq:S}
bK\le\frac12,\qquad
8b\ell\le1,\qquad 2b(t+1)_+\le\ln2 ;
\end{equation*}
in particular $b\le\frac14$, because $K\ge2$.
By \eqref{eq:halfbounds} and Lemmas~\ref{G:lem:halfbound} and~\ref{G:lem:U},
\begin{equation}\label{G:eq:musmall}
b\ell\le\mu\le2b\ell\le\frac14,
\qquad \Ut{}(x)^2\ge\frac12|x|^{-1/2}
\quad\big(x\le\min\{-1,t\}\big).
\end{equation}

Extend $\Ut{}$ to the bounded $C^1$ function
\begin{equation}\label{G:eq:eta}
\eta(x)=
\begin{cases}
\Ut{}(x),&x\le t,\\
1+b(1-e^{-(x-t)}),&x>t.
\end{cases}
\end{equation}
In particular $0<\eta\le1+b$ and $|\eta'|\le b$. Define
\begin{equation}\label{G:eq:wR}
\begin{gathered}
w=(\eta')^2+\mu\eta^2,\\
\cR(\Omega)=\int_\Omega w(x_1)\dd\ga
-b\int_{\partial\Omega}\eta(x_1)^2\dP.
\end{gathered}
\end{equation}
The function $\eta(x_1)$ is admissible in~\eqref{eq:lambda}, so
\begin{equation}\label{G:eq:testeta}
\lambda_b(\Omega)\le \lambda_b(S_t)+
\frac{\cR(\Omega)}{\int_\Omega\eta(x_1)^2\dd\ga}.
\end{equation}
By~\eqref{G:eq:fluxU},
\begin{equation}\label{G:eq:wH}
\int_{S_t}w(x_1)\dd\ga=b\,g(m).
\end{equation}

\medskip\noindent\emph{Strategy of the proof.} Sets of large perimeter are handled by the
constant test function. For the other competitors the deficit is small and, by \eqref{G:eq:BBJ},
the barycentre can be aligned with $-e_1$; by \eqref{G:eq:testeta} it is then
enough to show that $\cR(\Omega)\le0$, with equality only for half-spaces. To this aim we write
$\cR(\Omega)$ as $-b\,D(\Omega)$ plus errors over $\Omega\triangle S_t$ and on $\partial\Omega$
(Proposition~\ref{G:prop:identity}); near $\{x_1=t\}$ they are of order $b^2$ and are bounded by the
deficit through \eqref{G:eq:BBJ}. To control the part of $\partial\Omega$ lying far inside the
half-space, we replace $\Omega$ by the filled set $E_s=\Omega\cup S_{-s}$
(Lemma~\ref{G:lem:truncation}) and obtain $\cR(\Omega)/b\le-Z_s+2\capg_s$
(Proposition~\ref{G:prop:level}), where $Z_s\ge0$ collects the deficit of $E_s$ and a weighted
perimeter of $\Omega$ in $S_{-s}$, and $\capg_s$ is the Gaussian area of the artificial face
created on $\{x_1=-s\}$. Finally, a second truncation gives a level $s$ at which $Z_s\ge4\capg_s$
(Lemma~\ref{G:lem:cap}), so that $\cR(\Omega)\le-\frac b2Z_s\le0$.

\paragraph{Barycentric estimates.}

With $D$, $\barc$ and $\asym$ as in \eqref{G:eq:deficits}, we measure the distance of a set $E$
from a half-space in the fixed direction $e_1$ by
\[
\asymone(E)=g(\ga(E))+\barc_1(E),\qquad
\Exc(E)=\int_{\partial^*E}(1-\nu_1)\dP,
\]
where $\barc_1(E)$ is the first component of $\barc(E)$. We also set
\begin{equation}\label{G:eq:CB}
C_B=c_B\big(1+(|t|+1)^2\big),\qquad
g_* =\min\{\ph(t),\ph(t+1)\}>0.
\end{equation}
Since $g$ is concave, $g(v)\ge g_*$ when $v\in[m,\Phi(t+1)]$; moreover $C_B\ge2$, because $c_B\ge1$.

\begin{lemma}\label{G:lem:excess}
Let $E$ have finite Gaussian perimeter, $0<\ga(E)<1$, and let
$S_{t_E}=\{x_1<t_E\}$ with $\Phi(t_E)=\ga(E)$. Then
\begin{align}
\Exc(E)&=D(E)+\asymone(E),\label{G:eq:excessidentity}\\
\asymone(E)&=\int_{E\triangle S_{t_E}}|x_1-t_E|\dd\ga\ge0.
\label{G:eq:momentidentity}
\end{align}
If $\barc_1(E)<0$ and $\barc'(E)$ is the tangential component of the barycentre, then
\begin{equation}\label{G:eq:alignmenterror}
\asymone(E)\le\asym(E)+\frac{|\barc'(E)|^2}{2|\barc_1(E)|}.
\end{equation}
\end{lemma}
\begin{proof}
By the Gauss--Green formula for the field $\phi_ne_1$,
$\int_{\partial^*E}\nu_1\dP=-\barc_1(E)$, which is \eqref{G:eq:excessidentity}; this is the
fixed-direction form of the excess identity in~\cite[Corollary~2]{BBJ}. Since
$\int_{S_{t_E}}x_1\dd\ga=-g(\ga(E))$ and $\ga(E\setminus S_{t_E})=\ga(S_{t_E}\setminus E)$, we get
\eqref{G:eq:momentidentity}. Finally, if $\barc_1(E)<0$, then
$\asymone(E)-\asym(E)=|\barc(E)|-|\barc_1(E)|\le|\barc'(E)|^2/(2|\barc_1(E)|)$. For the use of the
Gauss--Green formula on unbounded sets, here and in the sequel, see the end of the proof of
Lemma~\ref{G:lem:truncation}.
\end{proof}

\paragraph{Comparison identity.}
$\cR(\Omega)$ is compared with $\cR(S_t)$, which vanishes by \eqref{G:eq:wH}. The outcome is
Corollary~\ref{G:cor:basic}, in which the errors are split into a part above a level $-s$,
controlled by the moment $\mathsf B_s$, and a far tail.
Let
\begin{equation}\label{G:eq:zetakappa}
\zeta=1-\eta^2,\qquad \kappa=\zeta'-x\zeta.
\end{equation}
The function $\zeta$ is bounded and $C^1$; $\kappa$ grows at most linearly.

\begin{proposition}\label{G:prop:identity}
For every competitor $\Omega$,
\begin{equation}\label{G:eq:exact}
\cR(\Omega)=-bD(\Omega)+V_1+bV_2
+b\int_{\partial\Omega}\zeta(x_1)(1-\nu_1)\dP,
\end{equation}
where
\begin{align*}
V_1={}&\int_{\Omega\setminus S_t}(w-w(t))\dd\ga
+\int_{S_t\setminus\Omega}(w(t)-w)\dd\ga,\\
V_2={}&\int_{\Omega\setminus S_t}(\kappa-\kappa(t))\dd\ga
-\int_{S_t\setminus\Omega}(\kappa-\kappa(t))\dd\ga.
\end{align*}
\end{proposition}
\begin{proof}
Equal masses and~\eqref{G:eq:wH} give $\int_\Omega w\dd\ga=b\,g(m)+V_1$.
On the boundary write
\[
-b\int\eta^2\dP=-bP_\ga(\Omega)
+b\int\zeta\nu_1\dP+b\int\zeta(1-\nu_1)\dP.
\]
The divergence of $\zeta(x_1)\phi_ne_1$ is $\kappa(x_1)\phi_n$. Hence
\[
\int_{\partial\Omega}\zeta\nu_1\dP
=\int_\Omega\kappa\dd\ga=V_2,
\]
because $\int_{S_t}\kappa\dd\ga=\zeta(t)\ph(t)=0$ and the masses are equal. Combining the formulas proves~\eqref{G:eq:exact}.
\end{proof}

\begin{lemma}\label{G:lem:pointwise}
Assume~\eqref{G:eq:S} and put
\[
C_v=2t_++8\ell,\qquad C_\kappa=5+3|t|,\qquad C_\ell=C_v+C_\kappa.
\]
For $x>t$,
\begin{equation}\label{G:eq:pointwiseright}
\zeta(x)\le0,\quad w(x)-w(t)\le6\ell b^2(x-t),\quad
\kappa(x)-\kappa(t)\le C_\kappa b(x-t).
\end{equation}
For $x<t$,
\begin{equation}\label{G:eq:pointwiseleft}
\begin{gathered}
0\le w(t)-w(x)\le\min\{b^2+\mu,C_vb^2(t-x)\},\\
\kappa(x)-\kappa(t)\ge0.
\end{gathered}
\end{equation}
For $x\le t$ and $x<0$,
\begin{equation}\label{G:eq:kappaleft}
\kappa(x)-\kappa(t)=|x|(1-\Ut{}(x)^2)-2\Ut{}(x)\Ut{}'(x)+2b.
\end{equation}
\end{lemma}
\begin{proof}
On the right write $\tau=x-t>0$, $\theta=1-e^{-\tau}\le\min\{1,\tau\}$. Then
$\eta=1+b\theta$, $\eta'=be^{-\tau}$ and $\eta^2-1\le3b\theta$, because $b\theta\le1$. Thus
\[
w-w(t)=b^2(e^{-2\tau}-1)+\mu(\eta^2-1)
\le3\mu b\theta\le6\ell b^2\tau.
\]
Also $\kappa=-2\eta\eta'+x(\eta^2-1)$, $\kappa(t)=-2b$, and
\[
\kappa-\kappa(t)\le2b(1-e^{-\tau})+3b\theta x_+
\le b\big(2+3(|t|+1)\big)\tau.
\]
For the last step use $x_+\le|t|+\tau$ and $\theta\tau\le\tau$.

On the left,
\[
w(t)-w=b^2-(\Ut{}')^2+\mu(1-\Ut{}^2),
\]
with both terms nonnegative. Expanding the derivative in
\eqref{G:eq:Uequation} and using \eqref{G:eq:Uprime}, we get
$\Ut{}''\le x_+b+\mu\le b(t_++2\ell)$. Therefore
\[
b-\Ut{}'(x)\le b(t_++2\ell)(t-x),\qquad
b^2-(\Ut{}')^2\le2b(b-\Ut{}'),
\]
and $\mu(1-\Ut{}^2)\le4\ell b^2(t-x)$. This proves the bounds for $w$.
Finally
\[
\kappa=-2\Ut{}\Ut{}'-x(1-\Ut{}^2),\qquad
\kappa'=-2(\Ut{}')^2-2\mu \Ut{}^2-(1-\Ut{}^2)\le0,
\]
which proves the remaining assertions.
\end{proof}

For $s\ge|t|$ define
\begin{equation}\label{G:eq:tailnotation}
\begin{gathered}
S_{-s}=\{x_1<-s\},\qquad \cN_s=S_{-s}\setminus\overline\Omega,
\qquad \delta_s=\ga(\cN_s),\\
\mathsf B_s=\int_{(\Omega\triangle S_t)\cap\{x_1>-s\}}
|x_1-t|\dd\ga.
\end{gathered}
\end{equation}

\begin{corollary}\label{G:cor:basic}
Under~\eqref{G:eq:S}, for $s\ge|t|$,
\begin{align}\label{G:eq:basic}
\frac{\cR(\Omega)}b\le{}&-D(\Omega)
+\int_{\partial\Omega\cap\{x_1<t\}}(1-\Ut{}^2)(1-\nu_1)\dP\notag\\
&-\int_{\cN_s}(\kappa-\kappa(t))\dd\ga
+C_\ell b\mathsf B_s+(1+2\ell)\delta_s.
\end{align}
\end{corollary}
\begin{proof}
The boundary term in~\eqref{G:eq:exact} is nonpositive on $\{x_1>t\}$.
Use~\eqref{G:eq:pointwiseright} on $\Omega\setminus S_t$ and the linear left bound for $w(t)-w$ on $(S_t\setminus\Omega)\cap\{x_1>-s\}$. The corresponding coefficients are bounded by $C_\ell$, since $C_v\ge6\ell$. On $\cN_s$ use $b^2+\mu\le b(1+2\ell)$, which follows from $b\le1$ and $\mu\le2b\ell$. In $V_2$, retain the negative tail contribution and discard the other nonpositive left contribution. This gives~\eqref{G:eq:basic}.
\end{proof}

\paragraph{Truncation identities.}
The filled set $E_s=\Omega\cup S_{-s}$ is in general not Lipschitz, so the following identities
are stated for sets of finite perimeter; they rely on the Gauss--Green formula on reduced boundaries,
on Federer's theorem and on the description of the reduced boundary of a union
(see~\cite[Theorems~15.9, 16.2 and~16.3]{Maggi}). For a set $F$ of locally finite perimeter we denote by
$F^{(0)}$ the set of its points of density zero.

Let $F$ have finite Gaussian perimeter and $0<\ga(F)<1$. We say that a level $s>0$ is
\emph{regular for $F$} if
\[
\cH^{n-1}\big(\partial^*F\cap\{x_1=-s\}\big)=0 ;
\]
since $P_\ga(F)<\infty$, all levels but countably many are regular. At a regular level
$P_\ga(F)=P_\ga(F;\{x_1>-s\})+P_\ga(F;S_{-s})$ and, by Federer's theorem~\cite[Theorem~16.2]{Maggi}, $\cH^{n-1}$-a.e.\ point of
the hyperplane $\{x_1=-s\}$ has density $0$ or $1$ for $F$. We put
\begin{equation}\label{G:eq:generaltruncation}
\begin{gathered}
F_s=F\cup S_{-s},\qquad \cN_s(F)=S_{-s}\setminus F,
\qquad \delta_s(F)=\ga(\cN_s(F)),\\
\capg_s(F)=\int_{\{x_1=-s\}\cap F^{(0)}}\phi_n\dd\cH^{n-1}.
\end{gathered}
\end{equation}
All equalities involving sets in this section are understood modulo null sets. For $F=\Omega$ the sets $\partial\Omega$ and $\partial^*\Omega$ differ by an $\cH^{n-1}$-null set, and a
point of the hyperplane which is not on $\partial\Omega$ has density $0$ exactly when it does not
belong to $\overline\Omega$, so that at a regular level
\begin{equation}\label{G:eq:capOmega}
\capg_s=\ph(s)\,\ga_{n-1}\big(\{y\in\R^{n-1}:(-s,y)\notin\overline\Omega\}\big);
\end{equation}
we take this formula as the definition of $\capg_s$ at every level $s>0$, so that
$s\mapsto\capg_s$ is a measurable function.
We write $E_s=\Omega\cup S_{-s}$ and omit the argument $\Omega$ from its tail quantities; the set
$\cN_s(\Omega)=S_{-s}\setminus\Omega$ differs from the set $\cN_s=S_{-s}\setminus\overline\Omega$ of
\eqref{G:eq:tailnotation} by a null set, and $\delta_s\le\ga(S_{-s})=\Phi(-s)$.

\begin{lemma}\label{G:lem:truncation}
Let $F$ have finite Gaussian perimeter and $0<\ga(F)<1$, and let $s>0$ be regular for $F$. Then
\begin{align}
\ga(F_s)&=\ga(F)+\delta_s(F),\notag\\
P_\ga(F_s)&=P_\ga(F;\{x_1>-s\})+\capg_s(F),\label{G:eq:truncperimeter}\\
\Exc(F_s)&=\int_{\partial^*F\cap\{x_1>-s\}}(1-\nu_1)\dP,
\label{G:eq:truncexcess}\\
\int_{\cN_s(F)}|x_1|\dd\ga
&=\capg_s(F)-\int_{\partial^*F\cap S_{-s}}\nu_1\dP.
\label{G:eq:truncmoment}
\end{align}
If $\ga(F)=\Phi(t_F)$ and $\ga(F_s)<1$, set
\[
\gap_s(F)=g(\ga(F))-t_F\delta_s(F)-g(\ga(F_s))\ge0.
\]
Then
\begin{align}\label{G:eq:truncdeficit}
D(F)={}&D(F_s)
+\int_{\partial^*F\cap S_{-s}}(1-\nu_1)\dP\notag\\
&-\int_{\cN_s(F)}(|x_1|+t_F)\dd\ga-\gap_s(F).
\end{align}
For the fixed half-line eigenfunction $\Ut{}$, if $s\ge\max\{0,-t\}$ (so that $-s\le t$),
\begin{align}\label{G:eq:weightedflux}
\int_{\cN_s(F)}\big(|x_1|\Ut{}^2+2\Ut{}\Ut{}'\big)\dd\ga
={}&\Ut{}(-s)^2\capg_s(F)\notag\\
&-\int_{\partial^*F\cap S_{-s}}\Ut{}^2\nu_1\dP.
\end{align}
If~\eqref{G:eq:S} holds and $s\ge\max\{1,-t\}$, then
\begin{equation}\label{G:eq:tailmass}
\delta_s(F)\le\frac{\capg_s(F)}s
+\frac2{\sqrt s}\int_{\partial^*F\cap S_{-s}}\Ut{}^2\dP.
\end{equation}
Finally, for $F=\Omega$ and $a>0$,
\begin{equation}\label{G:eq:capfubini}
\int_a^{2a}\capg_\sigma\dd\sigma
=\ga\big(\{-2a<x_1<-a\}\setminus\overline\Omega\big).
\end{equation}
\end{lemma}
\begin{proof}
At a regular level the hyperplane $\{x_1=-s\}$ meets $\partial^*F$ in an $\cH^{n-1}$-null set. By
the formula for the reduced boundary of a union~\cite[Theorem~16.3]{Maggi}, $\partial^*F_s$ consists,
up to $\cH^{n-1}$-null sets, of $\partial^*F\cap\{x_1>-s\}$, with the normal $\nu_F$, and of
$\{x_1=-s\}\cap F^{(0)}$, with the normal $e_1$. This
proves~\eqref{G:eq:truncperimeter}--\eqref{G:eq:truncexcess}.

Similarly, the reduced boundary of $\cN_s(F)$ consists of $\{x_1=-s\}\cap F^{(0)}$, with normal
$e_1$, and of $\partial^*F\cap S_{-s}$, with normal $-\nu_F$. Gauss--Green for $\phi_ne_1$ gives~\eqref{G:eq:truncmoment}. Substituting this identity in~\eqref{G:eq:truncperimeter} gives~\eqref{G:eq:truncdeficit}.
The isoperimetric profile satisfies
\begin{equation}\label{G:eq:Iderivatives}
g'(v)=-\Phi^{-1}(v),\qquad g''(v)=-\frac1{g(v)},\qquad 0<v<1 .
\end{equation}
The nonnegativity of $\gap_s(F)$ follows from concavity of $g$ and~\eqref{G:eq:Iderivatives}.

For~\eqref{G:eq:weightedflux}, use $\Ut{}(x_1)^2\phi_ne_1$ on $\cN_s(F)$; its divergence is $(2\Ut{}\Ut{}'-x_1\Ut{}^2)\phi_n$. For~\eqref{G:eq:tailmass}, use the field
\[
X(x)=\Phi(x_1)\phi_{n-1}(x')e_1,
\qquad \operatorname{div}X=\phi_n.
\]
This yields
\[
\delta_s(F)=\frac{\Phi(-s)}{\ph(s)}\capg_s(F)
-\int_{\partial^*F\cap S_{-s}}\frac{\Phi(x_1)}{\ph(x_1)}\nu_1\dP.
\]
The Mills bound $\Phi(x)/\ph(x)\le1/|x|$ for $x<0$ and~\eqref{G:eq:musmall} imply
\[
\frac1{|x_1|}\le\frac1{\sqrt s}|x_1|^{-1/2}
\le\frac2{\sqrt s}\Ut{}(x_1)^2\quad(x_1<-s).
\]
Discard the nonpositive flux where $\nu_1\ge0$ and use $|\nu_1|\le1$ on the remainder. This proves~\eqref{G:eq:tailmass}.

On unbounded sets the Gauss--Green formula is applied to the fields multiplied by smooth radial
cut-offs $\chi_R$, with $0\le\chi_R\le1$, $\chi_R\to1$ and $|\nabla\chi_R|\le C/R$: on $S_{-s}$ the
three fields are bounded in modulus by a constant times $\phi_n$ and $P_\ga(F)<\infty$, so the
identities follow by dominated convergence as $R\to\infty$. The same argument applies to the fields
used in Lemma~\ref{G:lem:excess} and Proposition~\ref{G:prop:identity}.

Equation~\eqref{G:eq:capfubini} is Fubini's theorem; the original boundary has Gaussian volume zero.
\end{proof}

The following exact relation expresses $\mathsf B_s$ through the filled set $E_s$.
\begin{lemma}\label{G:lem:Bidentity}
Suppose $s>0$, $s\ge|t|$ and $\ga(E_s)<1$. With
\[
\gap_s=g(m)-t\delta_s-g(m+\delta_s),
\]
one has
\begin{equation}\label{G:eq:Bidentity}
\mathsf B_s=\asymone(E_s)+\gap_s.
\end{equation}
If $\delta_s\le\min\{\Phi(t+1)-m,g_*\}$, then
\begin{equation}\label{G:eq:gapsmall}
0\le\gap_s\le\frac{\delta_s^2}{2g_*}\le\frac{\delta_s}2.
\end{equation}
\end{lemma}
\begin{proof}
Let $M_s=\int_{\cN_s}|x_1|\dd\ga$. The part of the moment~\eqref{G:eq:momentidentity} below $-s$ is $M_s+t\delta_s$. Hence
\[
\mathsf B_s=g(m)+\barc_1(\Omega)-M_s-t\delta_s,
\qquad \asymone(E_s)=g(m+\delta_s)+\barc_1(\Omega)-M_s.
\]
Subtracting gives~\eqref{G:eq:Bidentity}. Taylor's formula and~\eqref{G:eq:Iderivatives} give
$\gap_s=\delta_s^2/(2g(\xi))$ for some $\xi\in[m,m+\delta_s]$; the lower bound $g(\xi)\ge g_*$ proves~\eqref{G:eq:gapsmall}. The case $\delta_s=0$ is immediate.
\end{proof}

\paragraph{Estimate at a fixed level.}
Set
\begin{equation}\label{G:eq:C6}
C_0=t_++2\ell+3.
\end{equation}
Note that $C_0\ge3+|t|$: for $t<0$ this follows from the Mills bound $\Phi(t)\le\ph(t)/|t|$, that is,
$\ell\ge|t|$. In particular $16C_0^2\ge\max\{2|t|,1\}$.

\begin{proposition}\label{G:prop:level}
Suppose
\begin{equation}\label{G:eq:aligned}
\barc(\Omega)=-|\barc(\Omega)|e_1,\qquad
|\barc(\Omega)|\ge g(m)/2.
\end{equation}
Let $s$ be regular for $\Omega$ and satisfy
\begin{equation}\label{G:eq:levelconditions}
s\ge16C_0^2,\qquad
\Phi(-s)\le\min\{\Phi(t+1)-m,g_*\}.
\end{equation}
Assume~\eqref{G:eq:S} (in particular $b\le\frac14$) and
\begin{equation}\label{G:eq:levelsmall}
2b(|t|+s)(1+C_B)+C_\ell C_Bb\le\frac12 .
\end{equation}
Then
\begin{equation}\label{G:eq:levelestimate}
\frac{\cR(\Omega)}b\le-Z_s+2\capg_s,
\qquad Z_s=\frac12D(E_s)+\frac12Y_s\ge0,
\end{equation}
where
\[
Y_s=\int_{\partial\Omega\cap S_{-s}}\Ut{}^2\dP.
\]
\end{proposition}
\begin{proof}
By~\eqref{G:eq:levelconditions}, $\delta_s\le\Phi(-s)\le\min\{\Phi(t+1)-m,g_*\}$; in particular
$\ga(E_s)<1$, and the identities of Lemma~\ref{G:lem:truncation} apply. Put $e_s=\Exc(E_s)$ and
$\varepsilon_s=1-\Ut{}(-s)^2\le2b(|t|+s)$.

\emph{Cancellation of the far boundary.}
In~\eqref{G:eq:basic}, the boundary contribution on $\{-s<x_1<t\}$ is at most $\varepsilon_se_s$, because $\Ut{}$ is increasing and by~\eqref{G:eq:truncexcess}. On the far boundary it equals
\[
\int_{\partial\Omega\cap S_{-s}}(1-\nu_1)\dP
-\int_{\partial\Omega\cap S_{-s}}\Ut{}^2(1-\nu_1)\dP.
\]
By~\eqref{G:eq:truncdeficit},
\[
-D(\Omega)+\int_{\partial\Omega\cap S_{-s}}(1-\nu_1)\dP
=-D(E_s)+\int_{\cN_s}(|x_1|+t)\dd\ga+\gap_s.
\]
On $\cN_s$, formula~\eqref{G:eq:kappaleft} gives
\[
|x_1|+t-(\kappa-\kappa(t))
=|x_1|\Ut{}^2+2\Ut{}\Ut{}'+t-2b.
\]
Equation~\eqref{G:eq:weightedflux} therefore cancels the remaining normal flux:
\begin{align*}
&\int_{\cN_s}(|x_1|\Ut{}^2+2\Ut{}\Ut{}')\dd\ga
-\int_{\partial\Omega\cap S_{-s}}\Ut{}^2(1-\nu_1)\dP\\
&\hspace{30mm}=\Ut{}(-s)^2\capg_s-Y_s.
\end{align*}
Since $\Ut{}(-s)^2\le1$, we obtain
\begin{align}\label{G:eq:star}
\frac{\cR(\Omega)}b\le{}&-D(E_s)+\varepsilon_se_s+\capg_s-Y_s
+C_\ell b\mathsf B_s\notag\\
&+(t+2\ell+1-2b)\delta_s+\gap_s.
\end{align}

\emph{The barycentre of the filled set.}
Let $\Phi(t_s)=m+\delta_s$. Since $\delta_s\le\Phi(t+1)-m$, we have $t\le t_s\le t+1$ and
$\asym(E_s)\le C_BD(E_s)$ by~\eqref{G:eq:BBJ}, which applies because
$P_\ga(E_s)\le P_\ga(\Omega)+\ph(s)<\infty$ by~\eqref{G:eq:truncperimeter}. Also
\[
\barc_1(E_s)=\barc_1(\Omega)-\int_{\cN_s}|x_1|\dd\ga\le-g(m)/2,
\qquad \barc'(E_s)=\int_{\cN_s}x'\dd\ga.
\]
The tangential error is dimension-free: if $\barc'(E_s)\ne0$, choose its unit direction $e$ and use Cauchy--Schwarz to get
\begin{align*}
|\barc'(E_s)|^2
&\le\delta_s\int_{\cN_s}(x'\cdot e)^2\dd\ga\\
&\le\delta_s\int_{S_{-s}}(x'\cdot e)^2\dd\ga
=\delta_s\Phi(-s).
\end{align*}
The same bound is immediate if this vector vanishes. Since $\Phi(-s)\le g_*\le g(m)$,~\eqref{G:eq:alignmenterror} gives
\begin{equation}\label{G:eq:Esestimates}
\asymone(E_s)\le C_BD(E_s)+\delta_s,
\qquad e_s\le(1+C_B)D(E_s)+\delta_s.
\end{equation}
By Lemma~\ref{G:lem:Bidentity},
\begin{equation}\label{G:eq:Bsestimate}
\mathsf B_s\le C_BD(E_s)+\frac32\delta_s.
\end{equation}

\emph{Absorption.}
Insert~\eqref{G:eq:Esestimates}--\eqref{G:eq:Bsestimate} and
$\gap_s\le\delta_s/2$ into~\eqref{G:eq:star}. The coefficient of $D(E_s)$ is at most $-1/2$ by~\eqref{G:eq:levelsmall}. The coefficient of $\delta_s$ is at most
\[
\varepsilon_s+\frac32C_\ell b+t+2\ell+\frac32-2b
\le t_++2\ell+\frac52\le C_0.
\]
Here $\varepsilon_s\le\frac12$ follows from~\eqref{G:eq:levelsmall}, and $\frac32C_\ell b\le\frac38$ from~\eqref{G:eq:levelsmall} and $C_B\ge2$. Consequently
\begin{equation}\label{G:eq:absorbed}
\frac{\cR(\Omega)}b\le-\frac12D(E_s)+\capg_s-Y_s+C_0\delta_s.
\end{equation}
Equation~\eqref{G:eq:tailmass} and $s\ge16C_0^2$, with $C_0\ge3$, imply
\[
C_0\delta_s\le\frac14\capg_s+\frac12Y_s.
\]
Thus the right-hand side of~\eqref{G:eq:absorbed} is at most $-Z_s+\frac54\capg_s$, which implies~\eqref{G:eq:levelestimate}.
\end{proof}

\paragraph{Control of the artificial face.}
The integral of $\capg_\sigma$ over $[a,2a]$ is the measure of the part of the slab
$\{-2a<x_1<-a\}$ missing from $\Omega$; this set lies at distance at least $a+t$ from $\partial S_t$,
so its measure is controlled by a first moment, hence by the deficit of a deeper truncation
$E_{a'}$.

\begin{lemma}\label{G:lem:cap}
Suppose~\eqref{G:eq:aligned} and let $a$ satisfy
\begin{equation}\label{G:eq:aconditions}
a\ge16C_0^2,\qquad
\Phi(-a)\le\min\{\Phi(t+1)-m,g_*/4\}.
\end{equation}
Assume~\eqref{G:eq:S} and~\eqref{G:eq:levelsmall} with $s=2a$. Then, for every level $s\in[a,2a]$
which is regular for $\Omega$,
\begin{equation}\label{G:eq:capestimate}
(a+t)\int_a^{2a}\capg_\sigma\dd\sigma
\le(8C_B+1)Z_s+\capg_s.
\end{equation}
\end{lemma}
\begin{proof}
Fix a level $a'\in[4a,5a]$ regular for $\Omega$, and let $s\in[a,2a]$ be regular for $\Omega$. Since
$E_{a'}$ coincides with $\Omega$ on $\{x_1>-a'\}$, the level $s$ is regular for $E_{a'}$ as well, with
$\capg_s(E_{a'})=\capg_s$ and $(E_{a'})_s=E_s$. Let
$\Phi(t')=m+\delta_{a'}$ and $S_{t'}=\{x_1<t'\}$.

\emph{The intermediate missing slab.}
The set
\[
\Sigma=\{-2a<x_1<-a\}\setminus\overline\Omega
\]
is contained, up to null sets, in $S_{t'}\setminus E_{a'}$. On $\Sigma$ one has $t'-x_1\ge t+a>0$. Therefore~\eqref{G:eq:momentidentity} and~\eqref{G:eq:capfubini} give
\begin{equation}\label{G:eq:capstep1}
(a+t)\int_a^{2a}\capg_\sigma\dd\sigma
=(a+t)\ga(\Sigma)\le\asymone(E_{a'}).
\end{equation}

\emph{Quantitative isoperimetry for the deeper truncation.}
The barycentre argument in~\eqref{G:eq:Esestimates}, before discarding the tail factor, gives
\begin{equation}\label{G:eq:capstep2}
\asymone(E_{a'})\le C_BD(E_{a'})
+\frac{\delta_{a'}\Phi(-a')}{g(m)}.
\end{equation}
Indeed $\delta_{a'}\le\Phi(-a')\le\Phi(-a)$, so that $m+\delta_{a'}\le\Phi(t+1)$, and $\barc_1(E_{a'})\le-g(m)/2$.

\emph{Comparison of the two deficits.}
Apply~\eqref{G:eq:truncdeficit} to the finite-perimeter set $F=E_{a'}$ at level $s$. Its filled set is $E_s$. The two terms subtracted on the right-hand side of that identity are nonnegative: $\gap_s(E_{a'})\ge0$ and
$|x_1|+t'\ge s+t'\ge a+t>0$ on $\cN_s(E_{a'})$. Hence
\begin{align*}
D(E_{a'})
&\le D(E_s)+\int_{\partial^*E_{a'}\cap S_{-s}}(1-\nu_1)\dP\\
&\le D(E_s)+2P_\ga(\Omega;\{-a'<x_1<-s\}).
\end{align*}
The artificial face at $-a'$ has normal $e_1$ and contributes zero to this excess. On the old boundary in the displayed slab,~\eqref{G:eq:Uprime} and~\eqref{G:eq:levelsmall} with $s=2a$ give
\[
\Ut{}(x_1)^2\ge1-2b(t-x_1)
\ge1-2b(|t|+5a)\ge\frac12,
\]
because $2b(|t|+5a)\le6b(|t|+2a)\le2b(|t|+2a)(1+C_B)\le\frac12$.
It follows that
\begin{equation}\label{G:eq:capstep3}
D(E_{a'})\le D(E_s)+4Y_s\le8Z_s.
\end{equation}

\emph{The alignment error.}
Since $\delta_{a'}\le\delta_s$ and $\Phi(-a')/g(m)\le1/4$,~\eqref{G:eq:tailmass} gives
\begin{align*}
\frac{\delta_{a'}\Phi(-a')}{g(m)}
&\le\frac14\left(\frac{\capg_s}s+\frac2{\sqrt s}Y_s\right)\\
&\le\frac{\capg_s}{4s}+\frac{Z_s}{\sqrt s}
\le\capg_s+Z_s.
\end{align*}
Combining this with~\eqref{G:eq:capstep1}--\eqref{G:eq:capstep3} proves~\eqref{G:eq:capestimate}.
\end{proof}

\paragraph{Choice of level and coupling.}

All the constants introduced so far depend only on $m$ and on the absolute constant $c_B$. Let
\[
\varepsilon_m=\min\{\Phi(t+1)-m,g_*/4\}>0
\]
and define
\begin{equation}\label{G:eq:aexplicit}
a=a(m)=1+\max\left\{16C_0^2,
\sqrt{64C_B+10},-\Phi^{-1}(\varepsilon_m)\right\}.
\end{equation}
Then $a$ satisfies~\eqref{G:eq:aconditions} and
\begin{equation}\label{G:eq:alarge}
a^2>64C_B+10,
\end{equation}
and every $s\in[a,2a]$ satisfies~\eqref{G:eq:levelconditions}. Finally define
\begin{equation}\label{G:eq:bstar}
b_*(m)=\frac1{4(|t|+2a)(1+C_B)+2C_\ell C_B}>0.
\end{equation}
Every $0<b\le b_*(m)$ satisfies~\eqref{G:eq:levelsmall} at every $s\in[a,2a]$, the
conditions~\eqref{G:eq:S}, and $4C_BKb\le1$. The first assertion is clear. For the others let
$\Delta=1/b_*(m)$, and recall that $C_B\ge2$ and $C_\ell\ge5+8\ell\ge2K$. Then
$\Delta\ge2C_\ell C_B\ge4C_BK\ge8K$, which gives $4C_BKb\le1$ and $bK\le\frac12$;
$\Delta\ge4C_\ell\ge8\ell$, which gives $8b\ell\le1$; and $\Delta\ge24a\ge24\,C_0\ge24\,(t+1)_+$, which gives
$2b(t+1)_+\le\frac1{12}\le\ln2$.

\begin{proof}[Proof of Theorem~\ref{thm:F}]
Fix $0<b\le b_*(m)$ and a competitor $\Omega$.

\emph{Reduction to almost maximal barycentre.}
If
\[
P_\ga(\Omega)>\frac{g(m)}{1-bK},
\]
then~\eqref{eq:consttest} and~\eqref{G:eq:halflambda} give
\[
\lambda_b(\Omega)<-\frac{b\ell}{1-bK}\le \lambda_b(S_t).
\]
Otherwise
\[
D(\Omega)\le\frac{g(m) bK}{1-bK}\le2g(m) Kb.
\]
Quantitative isoperimetry gives
\[
\asym(\Omega)\le c_B(1+t^2)D(\Omega)
\le2C_B\,g(m)Kb\le g(m)/2.
\]
Thus $|\barc(\Omega)|\ge g(m)/2$, and after a rotation we may assume that~\eqref{G:eq:aligned} holds.

\emph{Selection of a regular level.}
Proposition~\ref{G:prop:level} and Lemma~\ref{G:lem:cap} apply at every level $s\in[a,2a]$ which is regular for $\Omega$, hence at almost every level. We claim that at one such level
\begin{equation}\label{G:eq:goodlevel}
Z_s\ge4\capg_s.
\end{equation}
Put $A=a^{-1}\int_a^{2a}\capg_\sigma\dd\sigma$. If $A=0$, then $\capg_s=0$ for almost every $s$, so~\eqref{G:eq:goodlevel} follows from $Z_s\ge0$ at almost every level. Suppose now $A>0$. If $Z_s<4\capg_s$ for almost every $s\in[a,2a]$,~\eqref{G:eq:capestimate} would imply
\[
a(a+t)A<(32C_B+5)\capg_s
\quad\text{for almost every }s\in[a,2a].
\]
Averaging gives
\[
a(a+t)A\le(32C_B+5)A,
\]
which is impossible because $a\ge2|t|$ and~\eqref{G:eq:alarge} imply
\[
a(a+t)\ge\frac{a^2}2>32C_B+5.
\]
The claim follows, and the chosen level can be taken in the full-measure set where all identities hold.

At this level~\eqref{G:eq:levelestimate} gives
\begin{equation}\label{G:eq:Rnegative}
\cR(\Omega)\le-\frac b2Z_s\le0.
\end{equation}
Using~\eqref{G:eq:testeta} proves~\eqref{comp}; the inequality is strict if $Z_s>0$.

\emph{Equality.}
If $\lambda_b(\Omega)=\lambda_b(S_t)$, the first alternative of the reduction is excluded, because there the inequality is strict; so~\eqref{G:eq:Rnegative} is available, and equations~\eqref{G:eq:testeta} and~\eqref{G:eq:Rnegative} force $Z_s=0$. Hence $D(E_s)=0$ and $Y_s=0$. Equation~\eqref{G:eq:goodlevel} also gives $\capg_s=0$. The tail estimate~\eqref{G:eq:tailmass} implies $\delta_s=0$. Thus $E_s=\Omega$ modulo null sets and, the perimeter depending only on the class of a set modulo null sets, $D(\Omega)=D(E_s)=0$. The equality case of Gaussian isoperimetry implies that $\Omega$ agrees almost everywhere with a half-space. Local Lipschitz regularity identifies its open representative with that half-space. Conversely every half-space of measure $m$ has eigenvalue $\lambda_b(S_t)$ by rotation invariance.
\end{proof}

\begin{remark}\label{G:rem:cont}
All the constants $\ell$, $K$, $C_v$, $C_\kappa$, $C_\ell$, $C_0$, $C_B$, $g_*$, $\varepsilon_m$ are continuous functions of
$m\in(0,1)$, and so is $a$, by \eqref{G:eq:aexplicit}. Hence $b_*(m)$, defined by
\eqref{G:eq:bstar}, is a continuous positive function of $m$, and it is bounded away
from zero on every compact subset of $(0,1)$.
With $c_B=160\pi^3$, formula~\eqref{G:eq:bstar} gives
$b_*(1/2)\approx1.6\cdot10^{-8}$. We made no attempt to optimize the constants, and this
sufficient bound is far from optimal: at the same measure, Theorem~\ref{thm:far} yields
counterexamples only for $b>q_{1/2}(0)\approx0.478$. The same applies to the threshold
$b_0(p)$ in~\eqref{eq:bzero}.
\end{remark}

\section{Fixed Gaussian perimeter}\label{sec:perimeter}

\subsection{Proof and sharpness of \texorpdfstring{Theorem~\ref{thm:C}}{Theorem 1.4}}

Theorem~\ref{thm:C} is a consequence of the following more precise statement, in which the
passage from $\Omega_0=\R^n\setminus F_0$ to $\Omega$ is the Gaussian counterpart of the
observation in~\cite{BFNT} that, for a negative Robin parameter, the first eigenvalue does not
increase when a closed set $K$ is removed from a convex set $\Omega$.

\begin{theorem}\label{thm:obstacle}
Let $n\ge1$ and $\Omega\in\cG_n$. Assume that $\R^n\setminus\Omega$ has a connected component $F_0$
which is convex and satisfies $\ga(F_0)\ge\frac12$. Let
\[
U_0=\Phi^{-1}(\ga(F_0))\ge0,\qquad\Omega_0=\R^n\setminus F_0\supset\Omega .
\]
The following assertions hold.
\begin{enumerate}
\item[\rm(i)] One has
$\partial F_0\subset\partial\Omega$, and for every $b>0$, with $\mu=\mu_b(-U_0)$ and
$\psi=W_\mu(-U_0-d_{F_0})$ on $\overline{\Omega_0}$
\begin{equation}\label{eq:obstacle}
Q^{\Omega}_b[\psi]+\mu\,\|\psi\|^2_{\Omega}\ \le\ -\int_{\Omega_0\setminus\Omega}\big(|\nabla\psi|^2+\mu\,\psi^2\big)\dd\ga-b\int_{\partial\Omega\setminus\partial F_0}\psi^2\dP\ \le\ 0 ;
\end{equation}
hence $\lambda_b(\Omega)\le\lambda_b(S_{-U_0})=\lambda_b(\Omega_0^\sharp)$.
\item[\rm(ii)] If $\Pg(\Omega)=p\le\ph(0)$, then $\sigma_p\le U_0$ and,
for every $b>0$,
\[
\lambda_b(\Omega)\ \le\ \lambda_b(S_{-U_0})\ \le\ \lambda_b(S_{-\sigma_p})=\Lambda_b(p);
\]
moreover $\lambda_b(\Omega)=\Lambda_b(p)$ for one $b>0$ if and only if $\Omega$ is a half-space.
\item[\rm(iii)] $\lambda_b(\Omega)=\lambda_b(S_{-U_0})$ for one
$b>0$ if and only if $\Omega$ is a half-space.
\end{enumerate}
\end{theorem}
\begin{proof}
$F_0$ is closed, being a component of a closed set, $F_0\ne\R^n$, and $F_0$ has nonempty
interior, because $\ga(F_0)>0$. Hence $\Omega_0$ has locally Lipschitz boundary and finite Gaussian perimeter
(Lemma~\ref{lem:mink}).

(i) Let $z\in\partial F_0$. If some ball $B_r(z)$ did not meet $\Omega$, it would be a connected
subset of $\R^n\setminus\Omega$ containing $z$, hence contained in the component $F_0$, and $z$
would be an interior point of $F_0$. So $\partial F_0\subset\partial\Omega$. The function
$\psi$ is bounded and Lipschitz on $\overline{\Omega_0}\supset\overline\Omega$, with $\psi=W_\mu(-U_0)$ on
$\partial F_0$ and $\psi>0$ everywhere. Splitting the integrals
over $\Omega_0=\Omega\cup(\Omega_0\setminus\Omega)$ and over
$\partial\Omega=\partial F_0\cup(\partial\Omega\setminus\partial F_0)$,
\[
Q^\Omega_b[\psi]+\mu\|\psi\|^2_{\Omega}=\Big(Q^{\Omega_0}_b[\psi]+\mu\|\psi\|^2_{\Omega_0}\Big)-\int_{\Omega_0\setminus\Omega}\big(|\nabla\psi|^2+\mu\psi^2\big)\dd\ga-b\int_{\partial\Omega\setminus\partial F_0}\psi^2\dP .
\]
The first bracket is nonpositive: by Lemma~\ref{lem:ehrhard}, applied to $F=F_0$, the set
$\Omega_0$ satisfies \eqref{eq:Lcond} with $\tau=U_0$, and Theorem~\ref{thm:layer}(ii) applies to
$\Omega_0$.

(ii) Since $\partial F_0\subset\partial\Omega$ and the reduced boundary of the convex set $F_0$ coincides with $\partial F_0$ up to an $\cH^{n-1}$-negligible set, $\Pg(\Omega)\ge\int_{\partial F_0}\phi_n\dd\cH^{n-1}=\Pg(F_0)$, and $\Pg(F_0)\ge g(\ga(F_0))=\ph(U_0)$ by \eqref{eq:isop}. Since
$\ph(\sigma_p)=p\ge\ph(U_0)$ with $\sigma_p,U_0\ge0$, we get $\sigma_p\le U_0$, i.e.\ $S_{-U_0}\subset S_{-\sigma_p}$, and
$\lambda_b(S_{-U_0})\le\lambda_b(S_{-\sigma_p})$ by Proposition~\ref{prop:halfmono}. If
$\lambda_b(\Omega)=\Lambda_b(p)$ then $\lambda_b(\Omega)=\lambda_b(S_{-U_0})$, and (iii) applies.
Conversely a half-space of perimeter $p$ satisfying the hypotheses is a rotation of $S^-_p$.

(iii) If $\lambda_b(\Omega)=\lambda_b(S_{-U_0})=-\mu$, the left-hand side of \eqref{eq:obstacle} is
nonnegative, so each term of the splitting vanishes. As $\psi>0$: $\ga(\Omega_0\setminus\Omega)=0$
and $\cH^{n-1}(\partial\Omega\setminus\partial F_0)=0$; and the first bracket vanishes, so that
$\Omega_0$ is a half-space by Theorem~\ref{thm:layer}(iii), applied to $\Omega_0$. A point of $\Omega_0\setminus\Omega$ cannot be
interior to the complement of $\Omega$, so it belongs to $\partial\Omega\setminus\partial F_0$, which is
relatively open in $\partial\Omega$; a nonempty relatively open subset of the locally Lipschitz
hypersurface $\partial\Omega$ has positive $\cH^{n-1}$ measure. Hence $\Omega=\Omega_0$. The converse
is clear.
\end{proof}

\begin{proof}[Proof of Theorem~\ref{thm:C}]
The case $\Pg(\Omega)=p$ is Theorem~\ref{thm:obstacle}(ii). If $\Pg(\Omega)=p'\le p$, then
$\lambda_b(\Omega)\le\Lambda_b(p')\le\Lambda_b(p)$ by Proposition~\ref{prop:halfmono}, with equality only
if $p'=p$ and $\Omega$ is a half-space.
\end{proof}

\begin{remark}\label{rem:hyp}
(1) \emph{Measure versus perimeter.} Under the hypotheses of Theorem~\ref{thm:obstacle},
$\ga(\Omega)\le\ga(\Omega_0)\le\frac12$, and the proof compares $\Omega$ with the half-space having the
measure of $\Omega_0$, not of $\Omega$. At fixed perimeter this is harmless, since the boundary of the
other components of the complement increases the perimeter. At fixed measure it is not: the
inequality $\lambda_b(\Omega)\le\lambda_b(\Omega^\sharp)$ is false in general
(Proposition~\ref{prop:far}(ii)).

(2) \emph{The restriction $p\le\ph(0)$.} A set with convex complement of measure at least
$\frac12$ may have perimeter larger than $\ph(0)$: for $n=2$, the complement of the closed disc of
measure $\frac12$ centred at the origin, whose radius is $r=\sqrt{2\ln2}$, has
$\Pg=r\,e^{-r^2/2}=\frac r2\approx0.589$. In this case there is no half-space of the same perimeter,
but Theorem~\ref{thm:obstacle}(i) still gives
$\lambda_b(\Omega)\le\lambda_b(S_{-U_0})\le\lambda_b(S_0)$.

(3) \emph{Sets with convex complement.} If the whole complement of $\Omega$ is convex, with measure
at least $\frac12$, then $\Omega_0=\Omega$ and the chain in Theorem~\ref{thm:obstacle}(ii) reads
$\lambda_b(\Omega)\le\lambda_b(\Omega^\sharp)\le\lambda_b(S^-_p)$: the first inequality is
Theorem~\ref{thm:A}, and the second one is an equality only if $\Pg(\Omega)=g(\ga(\Omega))$.
\end{remark}

We now show that, at fixed perimeter, the hypothesis $\ga(F_0)\ge\frac12$ cannot be weakened. The first step is the
standard first-order expansion of the eigenvalue in $b$; cf.~\cite{FK}.

\begin{lemma}\label{lem:firstorder}
Let $\Omega\in\cG_n$. Then there
are $C,b_0>0$, depending on $\Omega$, such that
\[
-\,b\,\frac{\Pg(\Omega)}{\ga(\Omega)}-C\,b^2\ \le\ \lambda_b(\Omega)\ \le\ -\,b\,\frac{\Pg(\Omega)}{\ga(\Omega)}\qquad(0<b\le b_0).
\]
\end{lemma}
\begin{proof}
The upper bound is \eqref{eq:consttest}. The embedding
$H^1(\Omega,\phi_n)\hookrightarrow L^2(\Omega,\phi_n)$ is compact; since $\Omega$ is connected, the
Poincar\'e--Wirtinger inequality $\|v\|^2_\Omega\le C_P\|\nabla v\|^2_\Omega$ holds for the functions with
$\int_\Omega v\dd\ga=0$. The trace inequality
$\int_{\partial\Omega}v^2\dP\le C_{\rm tr}(\|\nabla v\|^2_\Omega+\|v\|^2_\Omega)$ holds by the
continuity of the trace. Hence $\int_{\partial\Omega}v^2\dP\le C_2\|\nabla v\|^2_\Omega$ for
mean-zero $v$, with $C_2=C_{\rm tr}(1+C_P)$. Let $u\in H^1(\Omega,\phi_n)$, $u=\bar u+v$ with $\bar u$ constant
and $v$ of mean zero, and $P=\Pg(\Omega)$. Then
\begin{align*}
Q^\Omega_b[u]&\ge(1-bC_2)\|\nabla v\|^2-b\,\bar u^2P-2b\,|\bar u|\sqrt{PC_2}\,\|\nabla v\|\\
&\ge-b\,\bar u^2P\Big(1+\frac{bC_2}{1-bC_2}\Big)\ \ge\ -b\,\frac P{\ga(\Omega)}\,(1+2bC_2)\,\|u\|^2_\Omega
\end{align*}
for $b\le1/(2C_2)$, because $\|u\|^2_\Omega\ge\bar u^2\ga(\Omega)$.
\end{proof}

\begin{proposition}\label{prop:sharphalf}
Let $n\ge2$ and let $F$ be a compact convex set with nonempty interior, $\ga(F)<\frac12$ and
$\Pg(F)=p\le\ph(0)$; for instance, a closed ball of small radius. Let $\Omega=\R^n\setminus F$. There is $b_0>0$ such that, for $0<b\le b_0$,
\[
\lambda_b(\Omega)\ >\ \lambda_b(S^+_p)\ \ge\ \lambda_b(S^-_p)=\Lambda_b(p),
\]
where the second inequality is strict if $p<\ph(0)$ and is an equality if $p=\ph(0)$. Thus, for
small $b$, neither half-space of perimeter $p$ maximizes $\lambda_b$ among the sets of perimeter
$p$ with convex complement.
\end{proposition}
\begin{proof}
$\Pg(\Omega)=\Pg(F)=p$. By \eqref{eq:isop} applied to the interior of $F$, which has measure smaller
than $\frac12$ and is not a half-space, $\ga(F)<\Phi(-\sigma_p)$; hence $\ga(\Omega)>\Phi(\sigma_p)=\ga(S_{\sigma_p})$, where $S_{\pm\sigma_p}=S^\pm_p$, and
$p/\ga(\Omega)<p/\Phi(\sigma_p)$. The exterior $\Omega$ of the compact convex body is connected for $n\ge2$
and has compact Lipschitz boundary; hence $\Omega\in\cG_n$ by Remark~\ref{rem:Sn}(jjj). Thus Lemma~\ref{lem:firstorder} gives
$\lambda_b(\Omega)\ge-b\,p/\ga(\Omega)-Cb^2$, while
$\lambda_b(S_{\sigma_p})\le-b\,p/\Phi(\sigma_p)$ by \eqref{eq:consttest}. Therefore $\lambda_b(\Omega)>\lambda_b(S_{\sigma_p})$
for $0<b\le b_0$, after decreasing $b_0$ so that $C\,b_0<p/\Phi(\sigma_p)-p/\ga(\Omega)$.
The comparison between $S_{\sigma_p}$ and $S_{-\sigma_p}$ follows from
Proposition~\ref{prop:halfmono}.
\end{proof}

Applying Proposition~\ref{prop:sharphalf} to balls of measure close to $\frac12$, we obtain
the optimality of the threshold.

\begin{corollary}\label{cor:optimal}
Let $n\ge2$. For every $m_1\in(0,\frac12)$ there is a closed ball $F$ with
\[
m_1<\ga(F)<\tfrac12,\qquad p:=\Pg(F)<\ph(0),
\]
such that $\Omega=\R^n\setminus F$, which has Gaussian perimeter $p$ and convex complement, satisfies
\[
\lambda_b(\Omega)\ >\ \lambda_b(S^+_p)\ >\ \lambda_b(S^-_p)=\Lambda_b(p)\qquad\text{for all sufficiently small }b>0 .
\]
Consequently the hypothesis $\ga(F_0)\ge\frac12$ of Theorem~\ref{thm:C} and of
Theorem~\ref{thm:obstacle}(ii) cannot be replaced by $\ga(F_0)\ge m_1$ for any $m_1<\frac12$, even in the class of complements of balls.
\end{corollary}
\begin{proof}
Choose $t<0$ so close to $0$ that $\Phi(t)>m_1$, and let $F_R=\overline B_R((t-R)e_1)$, $R>0$.
The interiors of these balls increase to the half-space $S_t$ as $R\to\infty$, so that
$\ga(F_R)\uparrow\Phi(t)<\frac12$. Moreover $\Pg(F_R)\to\ph(t)<\ph(0)$: the part of
$\partial F_R$ inside $B_{\sqrt R}(te_1)$ is the graph over $\{x_1=t\}$ of a function $f_R$ with
$f_R\to t$ locally uniformly and $\sup|\nabla f_R|\to0$, so that dominated convergence applies,
while the rest of $\partial F_R$ lies
outside $B_{\sqrt R-|t|}$ and has Gaussian area at most
$(2\pi)^{-n/2}e^{-(\sqrt R-|t|)^2/2}\,\cH^{n-1}(\partial B_R)\to0$. Hence,
for $R$ large, $F=F_R$ satisfies $m_1<\ga(F)<\frac12$ and $\Pg(F)<\ph(0)$, and
Proposition~\ref{prop:sharphalf} applies, with strict second inequality since $p<\ph(0)$.
\end{proof}

At a fixed perimeter $p<\ph(0)$ the hypothesis $\ga(F_0)\ge\frac12$ of
Theorem~\ref{thm:obstacle} is equivalent to $\ga(F_0)\ge\Phi(\sigma_p)$, because
$\Pg(F_0)\le p$ and \eqref{eq:isop} excludes the values
$\ga(F_0)\in\big(\Phi(-\sigma_p),\Phi(\sigma_p)\big)$. Accordingly, the counterexamples of
Corollary~\ref{cor:optimal} have perimeter close to $\ph(0)$: the sharpness is over the family
of perimeter constraints.

\subsection{A curvature criterion}\label{sec:curv}

The second result at fixed perimeter requires no convexity: the bound on the Gaussian
measure is derived from a lower bound on the Gaussian mean curvature of the boundary, by the
generalized Heintze--Karcher inequality for manifolds with
density~\cite[Theorem~2.1]{Milman} (see also~\cite{HK,Bay,Mor}). The Robin
comparison then follows from Theorem~\ref{thm:layer}. On compact Riemannian manifolds with
boundary, comparison theorems of this type for the first Robin eigenvalue, with a
one-dimensional model problem, were proved by Savo~\cite{Savo} and by Li and
Wang~\cite{LW}. Theorem~\ref{thm:curv} is a Gaussian counterpart, in which the weighted Ricci
curvature is identically one, the model is a half-space, and the sets may be unbounded.

We say that an open set $\Omega$ has
\emph{boundary of class $C^2$} if every boundary point has a neighbourhood in which $\Omega$ is the
subgraph of a $C^2$ function, in suitable coordinates. Then the outer normal $\nu$ is of class
$C^1$ on $\partial\Omega$; we denote by $\kappa_1,\dots,\kappa_{n-1}$ the principal curvatures with
respect to $\nu$ (nonnegative if $\Omega$ is convex), by $H=\sum_i\kappa_i$ their sum, and by
\[
H_\ga(y)=H(y)-y\cdot\nu(y),\qquad y\in\partial\Omega,
\]
the \emph{Gaussian mean curvature} of $\partial\Omega$. For the half-space $S_{-\tau}$ one has
$H_\ga\equiv\tau$; for the centred ball $B_r$, $H_\ga\equiv\frac{n-1}r-r$; for the exterior of $B_r$,
$H_\ga\equiv r-\frac{n-1}r$. For $n=1$, $H=0$ and $H_\ga(e)=\mp e$ at a right, respectively left,
endpoint $e$ of a component of $\Omega$.

\begin{proposition}\label{prop:curv}
Let $\Omega\in\cG_n$ have boundary of class $C^2$, and let $\tau\in\R$ be such that $H_\ga\ge\tau$ on
$\partial\Omega$. Then, for every $s>0$,
\begin{equation}\label{eq:curvlayers}
L_\Omega(s)\ \le\ \int_{\partial\Omega}\int_0^se^{-\sigma H_\ga(y)-\sigma^2/2}\dd\sigma\dP(y)\ \le\ \frac{\Pg(\Omega)}{\ph(\tau)}\Big[\Phi(-\tau)-\Phi(-\tau-s)\Big],
\end{equation}
that is, the layer condition \eqref{eq:Lcond} holds. Consequently
\begin{equation}\label{eq:HKmeasure}
\ga(\Omega)\le\Pg(\Omega)\,\frac{\Phi(-\tau)}{\ph(\tau)}\qquad\text{and}\qquad\lambda_b(\Omega)\le\lambda_b(S_{-\tau})\quad\text{for every }b>0 .
\end{equation}
\end{proposition}
\begin{proof}
If $x\in\Omega$ and $d(x)=\sigma\le s$, then $x=y-\sigma\nu(y)$, where $y\in\partial\Omega$ is a
nearest boundary point; hence $\{x\in\Omega:\ d(x)\le s\}$ is contained in the one-sided
neighbourhood $\{y-\sigma\nu(y):\ y\in\partial\Omega,\ 0\le\sigma\le s\}$ of $\partial\Omega$. The first
inequality in \eqref{eq:curvlayers} is then the generalized Heintze--Karcher inequality of Bayle
and Morgan~\cite[Theorem~2.1]{Milman} in $\R^n$ endowed with the measure $\ga$, whose weighted Ricci
curvature is the identity: with respect to the inner normal $-\nu$, the generalized mean
curvature of $\partial\Omega$ at $y$ is $-H(y)+y\cdot\nu(y)=-H_\ga(y)$. Only the normal segments which minimize the distance from $\partial\Omega$ are involved: along them
$1-\sigma\kappa_i(y)\ge0$, so that the Jacobian $\prod_i(1-\sigma\kappa_i(y))$ of the map
$(y,\sigma)\mapsto y-\sigma\nu(y)$ is at most $e^{-\sigma H(y)}$, while
$\phi_n(y-\sigma\nu(y))=\phi_n(y)\,e^{\sigma\,y\cdot\nu(y)-\sigma^2/2}$. Since $H_\ga\ge\tau$ and
$e^{-\sigma\tau-\sigma^2/2}=\ph(\tau+\sigma)/\ph(\tau)$, the inner integral is at most
$\ph(\tau)^{-1}\int_0^s\ph(\tau+\sigma)\dd\sigma=\ph(\tau)^{-1}[\Phi(-\tau)-\Phi(-\tau-s)]$, which gives the
second one. The bound on the measure is the limit of \eqref{eq:curvlayers} as $s\to\infty$, and the
Robin comparison follows from Theorem~\ref{thm:layer}(ii).
\end{proof}

\begin{theorem}\label{thm:curv}
Let $n\ge1$ and $0<p\le\ph(0)$. Let $\Omega\in\cG_n$ have boundary of class $C^2$, Gaussian
perimeter $\Pg(\Omega)=p$, and
\begin{equation}\label{eq:curvcond}
H_\ga\ \ge\ \sigma_p\qquad\text{on }\partial\Omega .
\end{equation}
The following assertions hold.
\begin{enumerate}
\item[\rm(i)] For every $s>0$,
$L_\Omega(s)\le\Phi(-\sigma_p)-\Phi(-\sigma_p-s)=L_{S^-_p}(s)$, and therefore
\[
\ga(\Omega)\ \le\ \Phi(-\sigma_p)=\ga(S^-_p)\ \le\ \tfrac12 .
\]
\item[\rm(ii)] For every $b>0$, $\lambda_b(\Omega)\le\Lambda_b(p)$.
\item[\rm(iii)] If $\lambda_b(\Omega)=\Lambda_b(p)$ for one $b>0$, then
$\Omega$ is a half-space, i.e.\ a rotation of $S^-_p$.
\end{enumerate}
\end{theorem}
\begin{proof}
(i) Proposition~\ref{prop:curv} with $\tau=\sigma_p$: since $\Pg(\Omega)=p=\ph(\sigma_p)$, the factor
$\Pg(\Omega)/\ph(\tau)$ equals $1$, and \eqref{eq:curvlayers} reads $L_\Omega\le L_{S_{-\sigma_p}}$. Letting
$s\to\infty$, $\ga(\Omega)\le\Phi(-\sigma_p)$, and $\Phi(-\sigma_p)\le\frac12$ because $\sigma_p\ge0$.

(ii) By (i), condition \eqref{eq:Lcond} holds with $\tau=\sigma_p$, because
$\Pg(\Omega)/\ph(\sigma_p)=1$, and Theorem~\ref{thm:layer}(ii) applies.

(iii) If $\lambda_b(\Omega)=\Lambda_b(p)=-\mu$, then $Q^\Omega_b[\psi]+\mu\|\psi\|^2_\Omega\ge0$ for
$\psi=W_\mu(-\sigma_p-d)$, by the definition \eqref{eq:lambda}, so the integral in \eqref{eq:webid},
with $\tau=\sigma_p$, vanishes.
Since $-\widetilde G'>0$, and $L_\Omega-L_{S^-_p}$ is nonpositive and continuous, we get
$L_\Omega(s)=L_{S^-_p}(s)$ for every $s>0$. Letting $s\to\infty$, $\ga(\Omega)=\Phi(-\sigma_p)$. Hence
$\Pg(\Omega)=\ph(\sigma_p)=g(\Phi(-\sigma_p))=g(\ga(\Omega))$: equality holds in the isoperimetric inequality
\eqref{eq:isop}, and $\Omega$ is a half-space. A half-space of perimeter $p$ and measure
$\Phi(-\sigma_p)$ is a rotation of $S^-_p$.
\end{proof}

\begin{remark}\label{rem:curv}
The classes of sets in Theorems~\ref{thm:obstacle} and~\ref{thm:curv} are not contained in one
another. For $n\ge2$ and $r$ small, the centred ball $B_r$ satisfies \eqref{eq:curvcond}, because
$H_\ga\equiv\frac{n-1}r-r$ while $\sigma_{\Pg(B_r)}^2=2(n-1)\ln\frac1r+O(1)$ as $r\to0$; hence
$\lambda_b(B_r)<\Lambda_b(\Pg(B_r))$ for every $b>0$, while its complement is connected and not
convex. Conversely, for a smooth convex set $F$ with $\ga(F)\ge\frac12$ and $\Pg(F)\le\ph(0)$, the
curvature condition for $\Omega=\R^n\setminus F$ is the additional pointwise inequality
$x\cdot N-H_F\ge\sigma_p$, where $p=\Pg(F)$, $N=-\nu$ and $H_F=-H$, and it may fail. Finally, in
Theorem~\ref{thm:curv} nothing is assumed on the measure of $\Omega$, on its boundedness or on
convexity: the inequality $\ga(\Omega)\le\Phi(-\sigma_p)\le\frac12$ is a consequence of
\eqref{eq:curvcond}.
\end{remark}

\subsection{Proof of \texorpdfstring{Theorem~\ref{thm:G}}{Theorem 1.3}}\label{sec:smallbper}

We now prove Theorem~\ref{thm:G}, with an explicit threshold. Let $n\ge1$, $0<p\le\ph(0)$, $m_p=\Phi(-\sigma_p)=\ga(S^-_p)$, and
\begin{equation}\label{eq:bzero}
b_0(p)=\min_{m\in[m_p/2,\,m_p]}b_*(m)>0,
\end{equation}
with $b_*(m)$ given by \eqref{G:eq:bstar}; the minimum is positive by
Remark~\ref{G:rem:cont}.

\begin{proof}[Proof of Theorem~\ref{thm:G}]
Let $\Omega\in\cG_n$ with $\Pg(\Omega)=p$ and $\ga(\Omega)\le\frac12$, let $0<b\le b_0(p)$, and
let $m=\ga(\Omega)$; by \eqref{eq:revisop}, $m\le m_p$, with equality only for half-spaces.

If $m\ge m_p/2$, then $b\le b_*(m)$ and Theorem~\ref{thm:F} gives
$\lambda_b(\Omega)\le\lambda_b(S_{\Phi^{-1}(m)})$; since $\Phi^{-1}(m)\le-\sigma_p$,
Proposition~\ref{prop:halfmono} gives $\lambda_b(S_{\Phi^{-1}(m)})\le\lambda_b(S_{-\sigma_p})$. If equality holds
in both, the strict monotonicity forces $m=m_p$, and $\Omega$ is a half-space.

If $m<m_p/2$, the constant test function \eqref{eq:consttest} gives
$\lambda_b(\Omega)\le-b\,p/m<-2b\,p/m_p$. On the other hand $p/m_p=g(m_p)/m_p$, and
Lemma~\ref{G:lem:halfbound}, applied with $m_p$ in place of $m$, gives
$\Lambda_b(p)=\lambda_b(S_{-\sigma_p})\ge-b\,(p/m_p)/(1-bK_p)\ge-2b\,p/m_p$, where $K_p=2+p/m_p$ is the
constant $K$ of \eqref{eq:gK} for $t=-\sigma_p$; here $bK_p\le\frac12$, because $b\le b_*(m_p)$
satisfies~\eqref{G:eq:S} for $m=m_p$. Hence
$\lambda_b(\Omega)<\Lambda_b(p)$.

Conversely, $\lambda_b(\Omega)=\lambda_b(S^-_p)$ for every rotation $\Omega$ of $S^-_p$, by
Proposition~\ref{prop:spectral}.
\end{proof}

\medskip
\noindent\textbf{AI Usage Declaration.} The authors conceived and developed all the results and
proofs in this paper. Claude (Anthropic) was used as an AI assistant to discuss proof strategies,
assist in checking technical steps and help draft the text. The authors retain full
responsibility for the correctness and content of the final manuscript.

\end{document}